\pdfoutput=1
\documentclass[11pt]{amsart}
\usepackage[margin=2.5cm]{geometry}
\usepackage{amsmath,amssymb,amsthm,mathtools}
\usepackage{centernot}
\usepackage{tikz}
\usepackage[hyphens]{url}
\usepackage[colorlinks=true,linkcolor=blue,citecolor=blue,urlcolor=blue]{hyperref}
 
\newtheorem{theorem}{Theorem}
\newtheorem{proposition}{Proposition}
\newtheorem{lemma}{Lemma}
\newtheorem{corollary}{Corollary}
\newcommand{\runin}[1]{\par\smallskip\noindent\textit{#1}\enspace}
\newcommand{\E}{\mathbb{E}}
\newcommand{\Pp}{\mathbb{P}}
\newcommand{\Ph}{\widehat{\mathbb{P}}}
\newcommand{\Qh}{\widehat{\mathbb{Q}}}
\newcommand{\Pb}{\mathbb{Q}}
\newcommand{\Z}{\mathbb{Z}}
\newcommand{\Var}{\operatorname{Var}}
\newcommand{\Cov}{\operatorname{Cov}}
\newcommand{\Dist}{\mathrm{Dist}}
\newcommand{\sgn}{\operatorname{sgn}}
\newcommand{\one}{\mathbf 1}
\newcommand{\cP}{\mathcal P}
\newcommand{\cC}{\mathcal C}
\newcommand{\cF}{\mathcal F}
\newcommand{\pc}{p_c}
\newcommand{\lra}{\longleftrightarrow}
\newcommand{\nlra}{\centernot{\longleftrightarrow}}

\begin{document}
\sloppy

\title[Polynomial decay of the critical percolation one-arm probability]{Polynomial decay of the one-arm probability for critical percolation in dimensions three and higher}
\author[Yu Feng]{Yu Feng$^{\dagger}$}
\thanks{$^{\dagger}$yufeng\_proba@163.com, yuproba@umich.edu}
\makeatletter
\g@addto@macro\@setauthors{\par\vspace{4pt}{\centering\normalfont\small University of Michigan, Ann Arbor, USA\par}}
\makeatother

\begin{abstract}
Critical Bernoulli bond percolation on $\Z^d$ is expected to exhibit power-law behavior in every dimension $d\ge2$. In dimensions $3\le d\le10$, the absence of an infinite cluster at criticality was proved only recently, by arguments that give no rate of decay. Polynomial decay of the one-arm probability was previously known only for $d=2$ and $d\ge11$. We prove
that, for critical bond percolation on $\Z^d$ with $d\ge3$, the probability that the origin is connected by an open path to a vertex at distance $n$ is at most $Cn^{-\alpha}$ for some $\alpha=\alpha(d)>0$. Together with a polynomial lower bound, this implies the nontriviality of various critical exponents, assuming their existence. The main new ingredient is an inequality, valid on every finite graph, that bounds the probability that the cluster of a vertex, conditioned to reach a set $A$, misses a target set $T$ in terms of the probabilities that fixed paths from this vertex to $A$ are not connected to $T$. 
\end{abstract}

\subjclass[2020]{Primary 60K35; secondary 82B43}
\keywords{Bernoulli percolation, critical phenomena, one-arm probability, correlation inequalities}

\date{\today}
\renewcommand*{\shortauthors}{}
\maketitle

\section{Introduction}\label{sec:intro}
Broadbent and Hammersley \cite{BH57} introduced Bernoulli percolation as a model for the spread of a fluid
in a random medium. Each edge between nearest neighbors of $\Z^d$ is open with probability $p$ and closed
otherwise, independently of the other edges; we denote the corresponding measure by $\Pp_p$ and its expectation by $\E_p$.

Write $x\sim y$ if $x$ and $y$ are nearest neighbors, and $X\lra Y$ if an open path joins a vertex of $X$ to a vertex of $Y$; paths of length zero are allowed. Write $X\lra Y$ in $U$ if there is such a path with all its vertices in $U$, and $X\lra Y$ in a subgraph $H$ if there is such a path in $H$. The symbol $\nlra$ denotes the complementary events. Set
\[
\Lambda_n\coloneqq\{-n,\dots,n\}^d,\qquad\partial\Lambda_n\coloneqq\Lambda_n\setminus\Lambda_{n-1},\qquad\text{and}\qquad\cC_x\coloneqq\{y:x\lra y\},
\]
with $\Lambda_{-1}\coloneqq\emptyset$. For $x=(x_1,\dots,x_d)\in\Z^d$, write $\Lambda_n(x)\coloneqq x+\Lambda_n$, $\partial\Lambda_n(x)\coloneqq x+\partial\Lambda_n$ and $\|x\|\coloneqq\max_i|x_i|$. We study
\[
\theta(p)\coloneqq\Pp_p[|\cC_0|=\infty],\qquad\pc\coloneqq\inf\{p:\theta(p)>0\},\qquad\text{and}\qquad\pi(n)\coloneqq\Pp_{\pc}[0\lra\partial\Lambda_n].
\]
Here $\pc\in(0,1)$ for $d\ge2$ \cite[Theorem~1.10]{Gri99}. The one-arm probability $\pi(n)$ decreases to $\theta(\pc)$ as $n\to\infty$, and it is expected to decay like a power of $n$ \cite[Section~9.1]{Gri99}.

In two dimensions, polynomial bounds on $\pi(n)$ follow from the work of Harris, Kesten, Russo, and Seymour and Welsh \cite{Har60,Kes80,Rus78,SW78}. Building on Smirnov's work \cite{Smi01}, Lawler, Schramm and Werner \cite{LSW02} proved that the one-arm probability is $n^{-5/48+o(1)}$ as $n\to\infty$ for site percolation on the triangular lattice. For $d\ge11$, the lace expansion \cite{HS90,Har08,FvdH17}, combined with \cite{KN11}, shows that $\pi(n)$ is bounded above and below by constant multiples of $n^{-2}$ \cite[Theorem~1.6]{FvdH17}. The remaining range $3\le d\le10$ includes the physically most relevant case $d=3$. In this range, even the continuity of the phase transition, $\theta(\pc)=0$, had been a long-standing open problem for decades (see \cite[Section~8.3]{Gri99}, \cite[Conjecture~1]{DC22}; and \cite{BGN91,DST16} for half-spaces and slabs). Kozma and Nitzan \cite[Theorem~6]{KN24} reduced this problem to an inequality on finite graphs \cite[Conjecture~3]{KN24}. In 2026, this inequality, and with it the conjecture that $\theta(\pc)=0$, was proved by AI systems, first in a Lean formalization \cite{Led26} and then in \cite{CC26,Ope26}. Subsequent proofs and expositions of the inequality are given in \cite{BR26,Gou26,JLS26,Jor26}. These proofs of $\theta(\pc)=0$ proceed by contradiction and give no rate of decay for $\pi(n)$. Previously, the only quantitative upper bound on $\pi(n)$ that we know of was $\pi(n)\le\exp(-c\log^*n)$ for large $n$, with $\log^*$ the iterated logarithm, claimed in \cite[Theorem~1.1]{Pei26b}, and no polynomial upper bound on $\Pp_{\pc}[0\lra x]$ was known to us (see also \cite[Section~10.1]{Pei26a} for site percolation). By contrast, the argument of \cite{AKN87} shows that the probability that two neighbors of the origin lie in distinct open clusters that reach $\partial\Lambda_n$ decays polynomially in every dimension (see \cite[Theorem~1.1]{Cer15} for site percolation and \cite[Proposition~1]{DKT21} for bond percolation), polynomial decay of the one-arm probability holds at the critical point of slabs $\Z^2\times\{0,\dots,k\}$ \cite[Corollary~3.2]{NTW17}, and Hutchcroft \cite{Hut21} proved power-law upper bounds on the cluster volume for critical long-range percolation below the upper-critical dimension. With tools specific to the Ising model, polynomial decay of the one-arm probability of the critical FK-Ising model was proved for $d\ge4$ \cite{vEGPS25} and has been claimed for $d=3$ \cite[Theorem~1.1]{Pei26a}.

\begin{theorem}\label{thm:main}
For every $d\ge3$, there exist $c,C,\alpha\in(0,\infty)$ such that
\begin{equation}\label{eq:main}
cn^{-(d-1)/2}\le\pi(n)\le Cn^{-\alpha},\qquad\textup{for all }n\ge1.
\end{equation}
\end{theorem}

The lower bound is noted in \cite[after (4.5)]{GHK14} as an extension of an argument of Kesten \cite[Section~5]{Kes87}; it follows from an observation of Hammersley \cite{Ham57} (Section~\ref{sec:lower}). For $d=3$, it reads $\pi(n)\ge c/n$. The upper bound is new for $3\le d\le10$. Its proof uses neither $d\ge3$ nor planar duality, so it also applies to $d=2$, where polynomial decay is classical. The proof proceeds by contradiction, but the value of $\alpha$ can be made explicit (Section~\ref{sec:future}). Standard arguments give the following consequences.

\begin{corollary}\label{cor:conseq}
With $\alpha$ as in Theorem~\ref{thm:main}, there is $C'<\infty$ such that, for all $x\in\Z^d$ and $v\ge1$,
\[
\Pp_{\pc}[0\lra x]\le C'(1+\|x\|)^{-2\alpha}\qquad\textup{and}\qquad\Pp_{\pc}[|\cC_0|\ge v]\le C'v^{-\alpha/(d-\alpha)}.
\]
In particular, $\E_{\pc}\big[|\cC_0|^s\big]<\infty$ for every $s<\alpha/(d-\alpha)$.
\end{corollary}

In the other direction, the work of Aizenman and Barsky \cite{AB87} gives $\Pp_{\pc}[|\cC_0|\ge v]\ge cv^{-1/2}$ for all $v\ge1$ (see also \cite[Remark~2.7]{Hut21}).

Our main tool is an inequality for bond percolation on an arbitrary finite graph $G=(V,E)$, possibly with parallel edges. Each edge $e$ is open with probability $p_e\in[0,1]$, independently, and $\Pp$ denotes the law. For $o\in V$ and $A\subseteq V\setminus\{o\}$, set
\[
\cP(o,A)\coloneqq\{\text{self-avoiding paths }\gamma=(x_0,\dots,x_l):x_0=o,\ x_l\in A,\text{ and }x_i\notin A\text{ for }i<l\}.
\]
In connection events stated below, $\gamma$ stands for its set of vertices.

\begin{theorem}\label{thm:path}
Let $o\in V$ and $A\subseteq V\setminus\{o\}$ with $\Pp[o\lra A]>0$, and let $T\subseteq V$. Then
\begin{equation}\label{eq:path}
\Pp[o\nlra T\mid o\lra A]\le\Big(\max_{\gamma\in\cP(o,A)}\Pp[\gamma\nlra T]\Big)^{1/3}.
\end{equation}
\end{theorem}

The maximum in \eqref{eq:path} is over fixed paths, which need not be open. Every $\gamma\in\cP(o,A)$ ends in $A$, so \eqref{eq:path} implies
\begin{equation}\label{eq:cube}
\Pp[o\nlra T\mid o\lra A]\le\Big(\max_{a\in A}\Pp[a\nlra T]\Big)^{1/3},
\end{equation}
a cube-root version of the inequality
\begin{equation}\label{eq:KN}
\Pp[o\nlra T\mid o\lra A]\le\max_{a\in A}\Pp[a\nlra T].
\end{equation} 
Inequality \eqref{eq:KN} strengthens a conjecture of Kozma and Nitzan \cite[Conjecture~1]{KN24}, which van den Berg and van Engelenburg considered independently (see \cite{KN24}). It is implicit in \cite[Section~3.4]{Led26}, explicit in \cite{CC26}, and stated for general $T$ in \cite[Proposition~2.1]{Ope26}; see also \cite[Theorem~1]{Gou26} for $T=\{t\}$, and \cite[Theorem~1]{BR26} or \cite[Theorem~1]{Jor26} combined with the FKG inequality \cite{Har60,FKG71}. Even \eqref{eq:cube} implies the hypothesis \cite[Conjecture~3]{KN24} of the reduction of Kozma and Nitzan: if $t\in V$, $\delta\in(0,1)$, $\Pp[o\nlra A]<\delta$ and $\Pp[a\nlra t]<\delta$ for all $a\in A$, then $\Pp[o\nlra t]\le\Pp[o\nlra A]+\Pp[o\nlra t\mid o\lra A]<\delta+\delta^{1/3}$ by \eqref{eq:cube}. Hence Theorem~\ref{thm:path} together with \cite[Theorem~6]{KN24} gives a new proof of $\theta(\pc)=0$, independently of Sections~\ref{sec:arms} and~\ref{sec:exploration}.

More importantly, \eqref{eq:path} can be used to give polynomial estimates, whereas \eqref{eq:KN}, applied directly, cannot. Indeed, \eqref{eq:KN} compares the cluster of $o$ with single vertices, and a single vertex of $\Z^d$ is connected to distance $n$ with probability only $\pi(n)$. Hence, if $T$ is at distance $n$ from $A$, then the right-hand side of \eqref{eq:KN} is at least $1-\pi(n)$, which tends to $1$ since $\theta(\pc)=0$. The proofs of $\theta(\pc)=0$ via \cite{KN24} overcome this by contradiction, combining inequalities such as \eqref{eq:KN} with estimates for large boxes that follow from the assumption that $\theta(\pc)>0$ \cite[Lemmas~9--10]{KN24}. A quantitative version of this approach, based on \cite{Ope26}, is claimed to give only $\pi(n)\le\exp(-c\log^*n)$, and no better \cite[Theorem~1.1 and Section~5]{Pei26b}. In contrast, \eqref{eq:path} compares the cluster of $o$ with whole paths. A path crossing distance $r$ has at least $r$ vertices, so the expected number of its vertices connected to distance $r$ is at least $r\pi(r)$. If $\pi(n)$ does not decay polynomially, then there are arbitrarily large $r$ such that $\pi(n)$ is almost constant for $n$ of order $r$ (Lemma~\ref{lem:select}), and $r\pi(r)\to\infty$ along these scales. At such scales, a second-moment argument applied to suitably separated vertices of a path (Lemma~\ref{lem:var}) shows that $\Pp_{\pc}[\gamma\nlra T]$ is small for every fixed path $\gamma$ crossing distance of order $r$ and suitable sets $T$ at distance of order $r$ (Lemma~\ref{lem:quarter}). Then \eqref{eq:path} transfers this bound to the cluster of $o$ (Lemma~\ref{lem:extend}). The rest of the proof, which builds an infinite cluster at some $p'<\pc$ from these estimates, follows the renormalization of Kozma and Nitzan \cite[Section~4]{KN24}, in the form given in a recent preprint by OpenAI \cite[Sections~5 and~6.1--6.2]{Ope26}. We write this part out in a self-contained way, so that our proof does not rely on the correctness of \cite{Ope26}.

The rest of the paper is organized as follows. Section~\ref{sec:path} proves Theorem~\ref{thm:path}, the cornerstone of the paper. Sections~\ref{sec:arms} and~\ref{sec:exploration} prove the upper bound in Theorem~\ref{thm:main}. Section~\ref{sec:lower} proves the lower bound and Corollary~\ref{cor:conseq}, and Section~\ref{sec:future} lists several open questions.

\runin{Updates.} Gady Kozma informed the author of a preprint of Demin \cite{Dem26}, posted on Zenodo on 13~December 2026, which claims the polynomial decay in Theorem~\ref{thm:main}. The main results of the present paper, with complete proofs, were obtained before that date. The proof in \cite{Dem26} follows a similar strategy, also based on a comparison with deterministic paths \cite[Theorem~1.4]{Dem26}; the bound there for bond percolation is $4/(4+\log(1/\eta))$, where $\eta$ is the maximum in \eqref{eq:path}, instead of $\eta^{1/3}$. The proof of \cite[Theorem~1.4]{Dem26} is different from that of Theorem~\ref{thm:path}.

\section*{Acknowledgments}
The author is sincerely grateful to Jianping Jiang and Gady Kozma for reading an earlier version of this paper and for valuable comments. The author also thanks Gady Kozma for bringing the preprint \cite{Dem26} to the author's attention.

\section*{AI statement}
The proof of Theorem~\ref{thm:path} was developed in conversations
between the author and ChatGPT~6.2 Astra (OpenAI). The author has checked all proofs and takes full responsibility for the content of the paper.

\section{The path comparison: proof of Theorem~\ref{thm:path}}\label{sec:path}
In this section, $G=(V,E)$, the probabilities $p_e$ and $\Pp$ are as in Section~\ref{sec:intro}, and loops, that is, edges joining a vertex to itself, are discarded. An edge with endpoints $x$ and $y$ is written $\{x,y\}$ when no other edge joins $x$ and $y$. A superscript indicates the graph on which a measure is defined; for instance, $\Pp^{G'}$ is the product measure on a graph $G'$. A configuration is an element $\omega$ of $\Omega\coloneqq\{0,1\}^E$, with $\omega_e=1$ if $e$ is open, and $\cC_x$ is the open cluster of $x$. A function $f$ on $\Omega$ is increasing if $f(\omega)\le f(\tilde\omega)$ whenever $\omega_e\le\tilde\omega_e$ for every $e$, and decreasing if $-f$ is increasing. An event is increasing or decreasing if its indicator is, and the same terms apply on $\Z^d$. By the FKG inequality \cite{Har60,FKG71}, two increasing functions, or two decreasing ones, are positively correlated under $\Pp$.

\runin{Outline.} After the reduction below, we choose an open path $\Gamma$ from $o$ to $A$ at random, and write $\Pb$ for the joint law of $\omega$ and $\Gamma$. For an open $\gamma\in\cP(o,A)$, let $S$ be the set of vertices of $\gamma$ other than its last vertex, and let $b'$ be the number of open clusters off $\gamma$ (that is, after deleting all edges, but no vertices, of $\gamma$) that intersect $S$ but not $A$. Then $\Pb[\Gamma=\gamma\mid\omega]=2^{b'-|S|}$ (Lemma~\ref{lem:choice}). This is also the probability that independent fair colors on $S$, with the vertices of $A$ red, produce no open path off $\gamma$ between a red and a blue vertex (Lemma~\ref{lem:weight}), an identity of Edwards--Sokal type (\cite{ES88}, \cite[Theorem~6.2]{GHM01}; cf.\ \cite[Section~2.2]{vdBHK06}). Hence, given $\Gamma=\gamma$, the edges off $\gamma$ follow a product measure conditioned on this red--blue separation of $S$, that is, the law of $\omega$ under $\Ph_{S,A}$ (defined below) on the graph off $\gamma$. On $\{\Gamma=\gamma\}$, the event $\{o\nlra T\}$ means that $T$ is not connected to $S$ off $\gamma$, which has $\Pp$-probability $\Pp[\gamma\nlra T]$. Hence \eqref{eq:path} follows from the comparison $\Ph_{S,A}[T\nlra S]\le\Pp[T\nlra S]^{1/3}$ (Proposition~\ref{prop:miss}). We prove this inequality by deletion and contraction, and we handle the conditioning on the separation by a negative correlation inequality derived from \cite{vdBHK06} (Proposition~\ref{prop:negcor}).

\runin{Reduction to the case of degrees at most three.}In the proof of Theorem~\ref{thm:path}, we may assume that $G$ has no parallel edges and all degrees at most three, that $o$ and the vertices of $A$ have degree one, and that $T\cap(\{o\}\cup A)=\emptyset$. Indeed, adapting \cite[Section~5.6, item~2]{KN24}, we replace every $v\in V$ by a path $\tau_v$ with $\deg(v)+1$ vertices, where $\deg(v)$ is the number of edges incident to $v$. We attach these edges to distinct vertices of $\tau_v$, each keeping its probability $p_e$, and attach a new vertex $v^*$ to the remaining vertex of $\tau_v$; the new edges, those of the paths $\tau_v$ and those at the vertices $v^*$, are open with probability one. Set $A^*\coloneqq\{a^*:a\in A\}$ and $T^*\coloneqq\bigcup_{v\in T}\tau_v$. If every edge of $G$ has the same state in both graphs, then $\tau_u\lra\tau_v$ if and only if $u\lra v$ in $G$, so $\{o\lra A\}=\{o^*\lra A^*\}$ and $\{o\lra T\}=\{o^*\lra T^*\}$. For $\gamma^*\in\cP(o^*,A^*)$, the vertices $v$ such that $\gamma^*$ visits $\tau_v$, in order of visit and without consecutive repetitions, form a walk in $G$ from $o$ to $A$. Stopped at $A$ and loop-erased, this walk gives $\gamma\in\cP(o,A)$ with $\{\gamma\lra T\}\subseteq\{\gamma^*\lra T^*\}$, since $\gamma^*$ intersects $\tau_v$ for every $v\in\gamma$. Thus the left-hand sides of \eqref{eq:path} coincide for the two graphs, and the right-hand side for the new graph is at most that for $G$. Under these assumptions, every vertex of a path in $\cP(o,A)$ has at most one edge off the path, since the path uses two edges at each interior vertex and the only edge at each endpoint.

\runin{A random open path.}Let $o\in V$ and $A\subseteq V\setminus\{o\}$. On $\{o\lra A\}$, we define $\Gamma=(X_0,\dots,X_L)\in\cP(o,A)$ using auxiliary randomness independent of $\omega$, and set $\Gamma\coloneqq\emptyset$ otherwise. Then $\Pb=\Pp$ on events of $\omega$. Let $X_0\coloneqq o$. If $X_i\notin A$, set
\[
N_i\coloneqq\big\{y\notin\{X_0,\dots,X_i\}:\text{an open edge joins }X_i\text{ and }y,\text{ and }y\lra A\text{ in }V\setminus\{X_0,\dots,X_i\}\big\},
\]
and let $X_{i+1}$ be uniform in $N_i$. If $X_i\in A$, stop with $L\coloneqq i$. By induction, $X_i\lra A$ in $V\setminus\{X_0,\dots,X_{i-1}\}$. Hence $N_i\ne\emptyset$ when $X_i\notin A$, and the procedure stops with some $\Gamma\in\cP(o,A)$.

\begin{lemma}\label{lem:choice}
Assume that $G$ has no parallel edges and all degrees at most three, and that $o$ and the vertices of $A$ have degree one. Let $\gamma=(x_0,\dots,x_l)\in\cP(o,A)$, let $G'$ be the graph obtained by removing the edges of $\gamma$ (but not its vertices), and let $\omega'$ be the restriction of $\omega$ to $G'$. Set
\[
S\coloneqq\{x_0,\dots,x_{l-1}\}\qquad\textup{and}\qquad b'(\omega')\coloneqq\#\{\textup{open clusters of }\omega'\textup{ that intersect }S\textup{ but not }A\},
\]
where isolated vertices count as clusters. Then
\begin{equation}\label{eq:choice}
\Pb[\Gamma=\gamma\mid\omega]=\one\{\gamma\textup{ is open}\}\,2^{\,b'(\omega')-|S|}.
\end{equation}
\end{lemma}

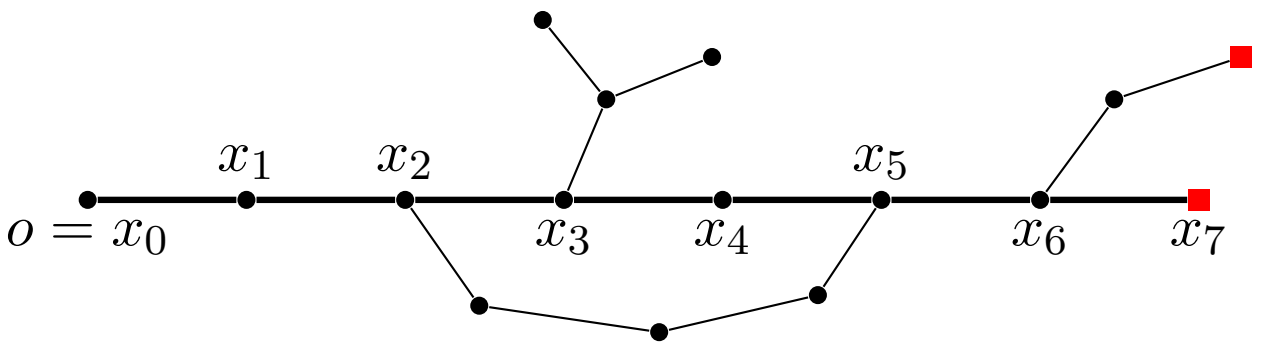
\begin{figure}[ht]
\centering
\begin{tikzpicture}[scale=0.7,v/.style={circle,fill,inner sep=1.2pt},a/.style={rectangle,fill=red,inner sep=2pt}]
\foreach \i in {0,...,6} \node[v] (x\i) at (1.5*\i,0) {};
\node[a] (x7) at (10.5,0) {};
\draw[very thick] (x0)--(x1)--(x2)--(x3)--(x4)--(x5)--(x6)--(x7);
\node[v] (p1) at (3.7,-1.0) {}; \node[v] (p2) at (5.4,-1.25) {}; \node[v] (p3) at (6.9,-0.9) {};
\draw (x2)--(p1)--(p2)--(p3)--(x5);
\node[v] (q1) at (4.9,0.95) {}; \node[v] (q2) at (5.9,1.35) {}; \node[v] (q3) at (4.3,1.7) {};
\draw (x3)--(q1)--(q2); \draw (q1)--(q3);
\node[v] (s1) at (9.7,0.95) {}; \node[a] (s2) at (10.9,1.35) {};
\draw (x6)--(s1)--(s2);
\node[below] at (x0) {$o=x_0$}; \node[above] at (x1) {$x_1$}; \node[above] at (x2) {$x_2$};
\node[below] at (x3) {$x_3$}; \node[below] at (x4) {$x_4$}; \node[above] at (x5) {$x_5$};
\node[below] at (x6) {$x_6$}; \node[below] at (x7) {$x_7$};
\end{tikzpicture}
\caption{An open path $\gamma=(x_0,\dots,x_7)$ (thick), the other open edges of the clusters of $\omega'$ that intersect $S=\{x_0,\dots,x_6\}$ (thin), and the vertices of $A$ (red squares). The procedure has two options exactly at $x_2$, whose cluster contains $x_5$, and at $x_6$, whose cluster intersects $A$; here $|S|=7$, $b'(\omega')=5$ (the clusters of $x_0$, $x_1$, $x_2$, $x_3$, $x_4$) and \mbox{$\Pb[\Gamma=\gamma\mid\omega]=\frac14$}.}
\label{fig:choice}
\end{figure}

\begin{proof}
Let $\gamma$ be open, so that $\Pb[\Gamma=\gamma\mid\omega]=\prod_{i<l}|N_i|^{-1}$, where $N_i$ is defined as above with $X_j$ replaced by $x_j$ for $j\le i$. In $G'$, the vertices $x_0$ and $x_l$ are isolated, and every other $x_i$ has degree at most one. Let $y_i$ be the neighbor of $x_i$ in $G'$, if any, and let $\cC'_i$ be the open cluster of $x_i$ in $\omega'$. Suppose that the procedure has followed $\gamma$ up to $x_i$, where $i<l$. Then $x_{i+1}\in N_i$. Any other element of $N_i$ is joined to $x_i$ by an open edge of $G'$, hence equals $y_i$. We claim that $y_i$ exists and lies in $N_i$ if and only if $\cC'_i$ contains some $x_j$ with $j>i$ or a vertex of $A$ (Figure~\ref{fig:choice}). If $y_i\in N_i$, take an open path from $y_i$ to $A$ avoiding $\{x_0,\dots,x_i\}$, and stop it at its first vertex in $\{x_{i+1},\dots,x_l\}\cup A$. It uses no edge of $\gamma$, so this vertex lies in $\cC'_i$. Conversely, take a self-avoiding open path in $\omega'$ from $x_i$ to its first vertex in $\{x_{i+1},\dots,x_{l-1}\}\cup A$. Its interior vertices have degree at least two in $G'$, hence lie outside $S\cup\{x_l\}$, and its first edge is $\{x_i,y_i\}$. Completed along $\gamma$ if it ends on $\gamma$, it shows that $y_i\in N_i$. Thus $|N_i|=2$ for every $x_i\in S$ whose cluster $\cC'_i$ intersects $A$ and, in each cluster that intersects $S$ but not $A$, for all its vertices in $S$ but the last one along $\gamma$. Hence $|N_i|=2$ for exactly $|S|-b'(\omega')$ indices $i<l$, and $|N_i|=1$ for the others, which proves \eqref{eq:choice}.
\end{proof}

\runin{Product measures conditioned on a red--blue separation.}Here $G$ is again arbitrary. Fix $S,A\subseteq V$ with $A\ne\emptyset$. We allow $S\cap A\ne\emptyset$, which will arise from the contraction in the proof of Lemma~\ref{lem:single} below. The vertices of $A$ are red. Those of $S\setminus A$ receive independent fair colors $\sigma\in\{\mathrm{red},\mathrm{blue}\}^{S\setminus A}$, with law $\lambda$. Let
\[
R_\sigma\coloneqq A\cup\{v\in S\setminus A:\sigma_v=\mathrm{red}\}\qquad\text{and}\qquad B_\sigma\coloneqq\{v\in S\setminus A:\sigma_v=\mathrm{blue}\}
\]
be the sets of red and blue vertices, and set $D_\sigma\coloneqq\{R_\sigma\nlra B_\sigma\}$ and
\begin{equation}\label{eq:b}
b(\omega)\coloneqq\#\{\text{open clusters of }\omega\text{ that intersect }S\text{ but not }A\}.
\end{equation}
Let $\Ph_{S,A}$ be the law of $(\omega,\sigma)$ under $\Pp\otimes\lambda$ conditioned on $\{\omega\in D_\sigma\}$; the event $\{\omega\in D_\sigma\}$ has probability at least $2^{-|S\setminus A|}$ by Lemma~\ref{lem:weight} below.

\begin{lemma}\label{lem:weight}
For every $\omega\in\Omega$,
\[
\lambda[\{\sigma:\omega\in D_\sigma\}]=2^{b(\omega)-|S\setminus A|}.
\]
Hence the law of $\omega$ under $\Ph_{S,A}$ has density proportional to $2^{b(\omega)}$ with respect to $\Pp$. Moreover, under $\Ph_{S,A}$ and given $\omega$, the colors of $S\setminus A$ are constant on open clusters, red on those intersecting $A$, and independent and fair on the other clusters intersecting $S$. In particular, for every $y\in V$,
\begin{equation}\label{eq:half}
\Ph_{S,A}[y\lra B_\sigma\mid\omega]=\tfrac12\one\{y\lra S,\,y\nlra A\}\le\tfrac12\one\{y\lra S\}.
\end{equation}
\end{lemma}

\begin{proof}
Given $\omega$, note that $\omega\in D_\sigma$ if and only if no open cluster contains both red and blue vertices. For a cluster $\cC$ intersecting $A$, this means that $\cC\cap(S\setminus A)$ is red, which has probability $2^{-|\cC\cap(S\setminus A)|}$. For a cluster $\cC$ intersecting $S$ but not $A$, it means that $\cC\cap S$ is monochromatic, which has probability $2^{1-|\cC\cap S|}$. Multiplying over clusters gives the first claim, and the others follow.
\end{proof}

\begin{proposition}\label{prop:miss}
Let $S,A\subseteq V$ with $A\ne\emptyset$, and let $p_e\in[0,1]$ for every $e$. For every $T\subseteq V$,
\[
\Ph_{S,A}[T\nlra S]\le\Pp[T\nlra S]^{1/3}.
\]
\end{proposition}

\begin{proof}[Proof of Theorem~\ref{thm:path}, given Proposition~\ref{prop:miss}]
We work under the assumptions of the reduction above. Let $\gamma\in\cP(o,A)$ with $\Pb[\Gamma=\gamma]>0$, and let $S,G',\omega'$ be as in Lemma~\ref{lem:choice}. As $\omega'$ is independent of the edges of $\gamma$, \eqref{eq:choice} gives, for every configuration $\xi$ of $G'$,
\[
\Pb[\Gamma=\gamma,\ \omega'=\xi]=2^{b'(\xi)-|S|}\,\Pp[\gamma\text{ is open}]\,\Pp[\omega'=\xi].
\]
Hence the law of $\omega'$ given $\Gamma=\gamma$ has density proportional to $2^{b'}$ with respect to $\Pp^{G'}$, the law of $\omega'$ under $\Pp$. As $b'$ is the function $b$ of \eqref{eq:b} for $G'$, Lemma~\ref{lem:weight} shows that this is the law of $\omega$ under $\Ph^{G'}_{S,A}$. On $\{\Gamma=\gamma\}$, the cluster of $o$ is the union of the clusters of the vertices of $\gamma$ in $\omega'$. As $x_l$ is isolated in $G'$ and $x_l\notin T$, we get $\{o\nlra T\}=\{T\nlra S\text{ in }G'\}$ on $\{\Gamma=\gamma\}$. Moreover, $\Pp^{G'}[T\nlra S]=\Pp[\gamma\nlra T]$. Indeed, an open path of $G$ from $T$ to $\gamma$, stopped at its first vertex on $\gamma$, uses no edge of $\gamma$, and it ends in $S$ because $x_l$ has degree one and $x_l\notin T$. Since, given $\Gamma=\gamma$, the configuration $\omega'$ has the law of $\omega$ under $\Ph^{G'}_{S,A}$, and $\{o\nlra T\}=\{T\nlra S\text{ in }G'\}$ on $\{\Gamma=\gamma\}$, Proposition~\ref{prop:miss} in $G'$ gives
\[
\Pb[o\nlra T\mid\Gamma=\gamma]=\Ph^{G'}_{S,A}[T\nlra S]\le\Pp^{G'}[T\nlra S]^{1/3}=\Pp[\gamma\nlra T]^{1/3},
\]
and averaging over $\gamma$ with respect to $\Pb[\Gamma=\cdot\mid o\lra A]$ proves \eqref{eq:path}.
\end{proof}

\runin{The cube-root bound: proof of Proposition~\ref{prop:miss}.}The main case would be a red target, $T=\{t\}$ with $t\in A$; a general $T$ can be merged into a new red vertex at the end. Since $b$ is decreasing, Lemma~\ref{lem:weight} and the FKG inequality give $\Ph_{S,A}[t\nlra S]\ge\Pp[t\nlra S]$. For the upper bound, we delete or contract one edge $\{t,y\}$ at a time. Since $t$ is red, opening this edge violates the separation only if $y\lra B_\sigma$. The next proposition shows that $\{y\lra B_\sigma\}$ is negatively correlated with $\{t\lra S\}$.

\begin{proposition}\label{prop:negcor}
Assume that $G$ has no parallel edges and that $p_e\in(0,1)$ for every $e$. For every $t\in A$ and $y\in V$,
\[
\Ph_{S,A}[t\lra S,\,y\lra B_\sigma]\le\Ph_{S,A}[t\lra S]\,\Ph_{S,A}[y\lra B_\sigma].
\]
\end{proposition}

\begin{proof}
We use \cite[Theorem~2.1]{vdBHK06}, which we state below. Let $G=(V,E)$ be a finite graph, let $p_e\in(0,1)$ for $e\in E$, and let $q\ge1$. The random-cluster measure is $\mu[\omega]\propto q^{k(\omega)}\prod_{e\in E}p_e^{\omega_e}(1-p_e)^{1-\omega_e}$ on $\{0,1\}^E$, where $k(\omega)$ is the number of connected components of $(V,\{e:\omega_e=1\})$. For $Z\subseteq V$, let $\mathcal E_Z$ be the set of edges that belong to open paths starting at vertices of $Z$. The theorem states: \emph{let $X$ and $Y$ be disjoint sets of vertices, and let $f$ and $g$ be bounded measurable functions of $(\mathcal E_X,\mathcal E_Y)$, each increasing in $\mathcal E_X$ and decreasing in $\mathcal E_Y$; then, under $\mu$ conditioned on $\{X\nlra Y\}$,}
\begin{equation}\label{eq:vdBHK}
\E[fg]\ge\E[f]\,\E[g].
\end{equation}
In \cite{vdBHK06}, $X$, $Y$ and $\mathcal E_X$ are denoted by $S$, $T$ and $C_S$. We use the case $q=1$, where $\mu=\Pp$.
Under $\Ph_{S,A}$ and given $\sigma$, the configuration $\omega$ has law $\Pp[\,\cdot\mid D_\sigma]$, and negative correlations need not survive averaging over $\sigma$. We therefore encode the colors by edges to two auxiliary vertices, so that \eqref{eq:vdBHK} is applied once, under a single separation event. Add to $G$ two vertices $r^*$ and $b^*$ and, for each $v\in S\setminus A$, the edges $\{v,r^*\}$ and $\{v,b^*\}$, open with probability $z\in(0,1)$, independently. Let $\Qh_z$ be the product measure on the new graph, and set
\[
D\coloneqq\{A\cup\{r^*\}\nlra b^*\}.
\]
As $t\in A$, the indicator $\one\{t\lra S\text{ in }G\}$ is increasing in $\mathcal E_{A\cup\{r^*\}}$, and $\one\{y\lra b^*\}$ is increasing in $\mathcal E_{\{b^*\}}$. Hence \eqref{eq:vdBHK} with $f=\one\{t\lra S\text{ in }G\}$ and $g=-\one\{y\lra b^*\}$ gives
\begin{equation}\label{eq:negz}
\Qh_z[t\lra S\text{ in }G,\ y\lra b^*\mid D]\le\Qh_z[t\lra S\text{ in }G\mid D]\,\Qh_z[y\lra b^*\mid D].
\end{equation}
Call $v\in S\setminus A$ red, blue or uncolored if exactly $\{v,r^*\}$, exactly $\{v,b^*\}$, or neither of them is open. On $D$, no $v$ has both open, as this would connect $r^*$ to $b^*$. Let $\mathcal U$ be the event that every $v\in S\setminus A$ is red or blue. Given $\mathcal U$, the colors $\sigma$ have law $\lambda$ and are independent of $\omega$. On $\mathcal U$, we have $D=\{\omega\in D_\sigma\}$. On $D\cap\mathcal U$, we have $\{y\lra b^*\}=\{y\lra B_\sigma\}$, since an open path from $y$ to $b^*$ enters $b^*$ from a blue vertex and avoids $r^*$. Hence $(\omega,\sigma)$ has law $\Ph_{S,A}$ under $\Qh_z[\,\cdot\mid D\cap\mathcal U]$. On $D$, at least $|S\setminus A|$ of the new edges are closed, and on $D\setminus\mathcal U$, at least $|S\setminus A|+1$. As the configuration of new edges in which every $v$ is red lies in $D$, we have $\Qh_z[D]\ge(z(1-z))^{|S\setminus A|}$, and summing over the $4^{|S\setminus A|}$ configurations of new edges gives $\Qh_z[D\setminus\mathcal U]\le4^{|S\setminus A|}(1-z)^{|S\setminus A|+1}$, so that $\Qh_z[\mathcal U^c\mid D]\le4^{|S\setminus A|}(1-z)z^{-|S\setminus A|}\to0$ as $z\uparrow1$.
Letting $z\uparrow1$ in \eqref{eq:negz} proves the proposition.
\end{proof}

\begin{lemma}\label{lem:single}
If $p_e\in(0,1)$ for every $e$ and $t\in A$, then
\begin{equation}\label{eq:single}
\Ph_{S,A}[t\nlra S]^3\le\Pp[t\nlra S].
\end{equation}
\end{lemma}

\begin{proof}
We prove \eqref{eq:single} by induction on $|E|$ (cf.\ \cite[Section~5.3]{KN24} and \cite[Section~3.3]{Led26}). Merge each family of parallel edges into one edge, open with probability $1-\prod_e(1-p_e)$. This preserves the law of the partition into open clusters under $\Pp$ and, by Lemma~\ref{lem:weight}, under $\Ph_{S,A}$. So we may assume that there are no parallel edges. If $t$ is isolated, both sides of \eqref{eq:single} equal $\one\{t\notin S\}$. Otherwise, fix an edge $e=\{t,y\}$. Since $\Pp[t\nlra S]$ is affine in $p_e$, it suffices to show that $\Ph_{S,A}[t\nlra S]^3$ is a convex function of $p_e$ whose values at $p_e\in\{0,1\}$ are controlled by induction. Let $G_0\coloneqq(V,E\setminus\{e\})$, and set
\[
m\coloneqq\Ph^{G_0}_{S,A}[t\nlra S],\qquad u\coloneqq\Ph^{G_0}_{S,A}[t\nlra S,\,y\lra S],\qquad\text{and}\qquad \beta\coloneqq\Ph^{G_0}_{S,A}[y\lra B_\sigma].
\]
Consider a configuration of $G_0$ without red--blue connections. Since $t$ is red, opening $e$ creates such a connection if and only if $y\lra B_\sigma$. On $\{t\nlra S\}$, opening $e$ preserves $\{t\nlra S\}$ if and only if $y\nlra S$, which implies $y\nlra B_\sigma$. Now $\Ph_{S,A}$ is obtained from $\Pp^{G_0}\otimes\lambda$ and an independent state of $e$, open with probability $p_e$, by conditioning on the separation. Decomposing according to the state of $e$ gives
\[
\Ph_{S,A}[t\nlra S]=M(p_e),\qquad\text{where }M(x)\coloneqq\frac{(1-x)m+x(m-u)}{(1-x)+x(1-\beta)}=\frac{m-xu}{1-x\beta}.
\]
By Proposition~\ref{prop:negcor} in $G_0$, we have $\Ph^{G_0}_{S,A}[t\lra S,\,y\lra B_\sigma]\le(1-m)\beta$. Hence, using \eqref{eq:half} in $G_0$ for the last inequality, we have
\[
\beta m\le\beta-\Ph^{G_0}_{S,A}[t\lra S,\,y\lra B_\sigma]=\Ph^{G_0}_{S,A}[t\nlra S,\,y\lra B_\sigma]\le\tfrac12u,
\]
so $u\ge2\beta m$. Moreover, $\beta\le\frac12$ by \eqref{eq:half}. Since $M'(x)=-(u-\beta m)(1-x\beta)^{-2}$ and $M''(x)=-2\beta(u-\beta m)(1-x\beta)^{-3}$, we have
\[
(M^3)''=3M^2M''+6M(M')^2=\frac{6M\,(u-\beta m)\,(u-2\beta m+x\beta u)}{(1-x\beta)^4}\ge0,\qquad\text{on }[0,1].
\]
Now $M(0)=\Ph^{G_0}_{S,A}[t\nlra S]$, and
\[
M(1)=\Ph^{G_0}_{S,A}[t\nlra S,\,y\nlra S\mid y\nlra B_\sigma]=\Ph^{G_1}_{S_1,A_1}[t_1\nlra S_1],
\]
where $G_1$ is obtained from $G$ by contracting $e$ into a vertex $t_1$, and $S_1$ and $A_1\ni t_1$ are the images of $S$ and $A$. Indeed, let $b_0$ and $b_1$ be the functions $b$ for $(G_0,S,A)$ and for $(G_1,S_1,A_1)$. Contracting $e$ merges $\cC_y$ with $\cC_t$, which intersects $A$. Hence $b_1=b_0-\one\{y\lra S,\,y\nlra A\}$, and \eqref{eq:half} gives $\Ph^{G_0}_{S,A}[y\nlra B_\sigma\mid\omega]=2^{b_1-b_0}$. So, under $\Ph^{G_0}_{S,A}[\,\cdot\mid y\nlra B_\sigma]$, the configuration $\omega$ has density proportional to $2^{b_1}$ with respect to $\Pp^{G_0}$. Moreover, $\{t\nlra S,\,y\nlra S\}$ in $G_0$ is $\{t_1\nlra S_1\}$ in $G_1$. The convexity of $M^3$ gives the first inequality below, and the induction hypothesis, that is, \eqref{eq:single} in $G_0$ and in $G_1$, which have fewer edges than $G$, gives the second:
\begin{align*}
\Ph_{S,A}[t\nlra S]^3=M(p_e)^3&\le(1-p_e)M(0)^3+p_eM(1)^3\\
&\le(1-p_e)\Pp^{G_0}[t\nlra S]+p_e\Pp^{G_1}[t_1\nlra S_1]=\Pp[t\nlra S].\qedhere
\end{align*}
\end{proof}

\runin{Remark.}The least exponent for which this convexity argument works is $3$: for $A=\{t\}$ and $S=\{y\}$ in the graph with the single edge $\{t,y\}$, we have $M(x)=(1-x)/(1-x/2)$, so that $(M^k)''(0)=k(k-3)/4<0$ for every real $k\in(0,3)$. With exponent $1$, \eqref{eq:path} fails for the $4$-cycle $(o,a,t,b)$ with $p_e=1/2$, $A=\{a,b\}$ and $T=\{t\}$ (cf.\ \cite[Section~5.7]{KN24}): the left-hand side is $5/12$, but $\Pp[\gamma\nlra T]=3/8$ for both $\gamma\in\cP(o,A)$. In fact, \eqref{eq:path} fails with every exponent $s>1/2$ in place of $1/3$. Let $A$ be the set of leaves of the binary tree of depth $n$ with root $o$, whose edges are open with probability $1/2$, join each leaf to a new vertex $t$ by an edge that is open with probability $\varepsilon$, and set $T\coloneqq\{t\}$ (following Marchal \cite{Mar98}, such trees are used in \cite[Corollary~2.2]{Dem26} for a related bound). The number of leaves connected to $o$ in the tree has expectation $1$, hence conditional expectation $1/\rho_n$ given $\{o\lra A\}$, where $\rho_n\coloneqq\Pp[o\lra A]$. For every $\gamma\in\cP(o,A)$, the number of leaves connected to $\gamma$ in the tree has expectation $1+n/2$, since each of the $n$ subtrees attached to $\gamma$ contributes $1/2$. Hence, as $\varepsilon\downarrow0$, we have
\[
\Pp[o\nlra T\mid o\lra A]=1-\varepsilon/\rho_n+O(\varepsilon^2)\qquad\text{and}\qquad\Pp[\gamma\nlra T]=1-\varepsilon(1+n/2)+O(\varepsilon^2),
\]
so \eqref{eq:path} with exponent $s$ requires $s\,\rho_n(1+n/2)\le1$. As $\rho_0=1$ and $\rho_{n+1}=\rho_n-\rho_n^2/4$, we have $n\rho_n\to4$, and letting $n\to\infty$ gives $s\le1/2$. Thus the optimal exponent in \eqref{eq:path} lies between $1/3$ and $1/2$; we do not know its value.

\begin{proof}[Proof of Proposition~\ref{prop:miss}]
First let $p_e\in(0,1)$ for every $e$. If $T=\emptyset$, both sides equal $1$, and if $T\cap S\ne\emptyset$, the left-hand side is $0$. So let $T\ne\emptyset$ and $T\cap S=\emptyset$. Merge $T$ into a vertex $t_T$, and set $A_T\coloneqq(A\setminus T)\cup\{t_T\}$. The open clusters of the new graph $G_T$ are those of $G$ that miss $T$, together with the union of the others, which contains $t_T$. Let $b_T$ be the function $b$ of \eqref{eq:b} for $(G_T,S,A_T)$. With expectations under $\Pp$, we have
\[
\Ph_{S,A}[T\nlra S]=\frac{\E[2^{b}\one\{T\nlra S\}]}{\E[2^{b}]}\le\frac{\E[2^{b_T}\one\{T\nlra S\}]}{\E[2^{b_T}]}=\Ph^{G_T}_{S,A_T}[t_T\nlra S]\le\Pp[T\nlra S]^{1/3}.
\]
The first equality is due to Lemma~\ref{lem:weight}. For the first inequality, note that the open clusters of $G$ that miss $T$ are also open clusters of $G_T$, and each of them counts in $b_T$ if and only if it counts in $b$. The open clusters of $G$ that intersect $T$ are merged into the cluster of $t_T\in A_T$, which does not count in $b_T$. Hence $b-b_T$ is the number of open clusters of $G$ that intersect $T$ and $S$ but not $A$. In particular, $b_T\le b$, and $b_T=b$ on $\{T\nlra S\}$, where no open cluster intersects both $T$ and $S$. So the two fractions have the same numerator, and the one on the right has the smaller denominator, as $\E[2^{b_T}]\le\E[2^b]$. In $G_T$, the edges of $G$ inside $T$ become loops, which are discarded, and the other edges are those of $G$. As $b_T$ and $\{T\nlra S\}=\{t_T\nlra S\}$ depend only on these other edges, the second equality is due to Lemma~\ref{lem:weight} in $G_T$. The last inequality is due to Lemma~\ref{lem:single} in $G_T$, since $t_T\in A_T$ and $\Pp^{G_T}[t_T\nlra S]=\Pp[T\nlra S]$. This proves the proposition when $p_e\in(0,1)$ for every $e$. The general case follows by continuity: $\Ph_{S,A}[T\nlra S]$ is a ratio of polynomials in $(p_e)$ whose denominator $\E[2^b]$ is at least $1$, and $\Pp[T\nlra S]$ is a polynomial in $(p_e)$, so both sides are continuous on $[0,1]^E$.
\end{proof}

\section{Scales where the one-arm probability is almost constant}\label{sec:arms}
In this section and in Section~\ref{sec:exploration}, $d\ge2$ is fixed, and constants may depend on $d$. We first reduce the upper bound in \eqref{eq:main} to Proposition~\ref{prop:noflat} below, which rules out scales at which $\pi(n)$ is almost constant. Assuming that such scales exist, we then show that among many separated vertices, some vertex is connected with high probability to a prescribed quarter-face (defined below) of a box centered at it (Lemma~\ref{lem:quarter} below). Section~\ref{sec:exploration} combines this with Theorem~\ref{thm:path} to prove Proposition~\ref{prop:noflat} by contradiction.

\begin{proposition}\label{prop:noflat}
There exist no sequence of positive integers $r_k\to\infty$ and constants $C_\star<\infty$ and $a\in(0,\frac12)$ such that
\begin{align}
&\lim_{k\to\infty}\pi(\lfloor tr_k\rfloor)/\pi(r_k)=1,\quad\textup{for every }t>0,\quad\textup{and}\label{eq:flat1}\\
&\pi(j)\le C_\star\pi(r_k)(r_k/j)^a,\quad\textup{for all }k\textup{ and all }1\le j\le r_k.\label{eq:flat2}
\end{align}
\end{proposition}

The upper bound in Theorem~\ref{thm:main} reduces to Proposition~\ref{prop:noflat} by the following lemma, applied to $f_j\coloneqq-\log_2\pi(2^j)$, $j\ge0$.

\begin{lemma}\label{lem:select}
Let $\varepsilon>0$, let $J\ge1$ be an integer, and let $f_0\le\dots\le f_J$ be real numbers with $12(f_J-f_0)<\varepsilon(J-3)$. Then there is an integer $m\in[J/3,2J/3]$ such that
\[
|f_i-f_m|\le\varepsilon|i-m|,\qquad\textup{for }0\le i\le J.
\]
\end{lemma}

\begin{proof}
This is a discrete Vitali covering argument. Call an integer interval $I=[i,i']\subseteq[0,J]$ with $i<i'$ bad if $f_{i'}-f_i>\varepsilon(i'-i)$, and call $|I|\coloneqq i'-i$ its length. For $n=1,2,\dots$, let $I_n$ be a bad interval of maximal length among those disjoint from $I_1,\dots,I_{n-1}$, until none is left. Since the $I_n$ are disjoint and $(f_j)$ is nondecreasing, we have $\varepsilon\sum_n|I_n|\le f_J-f_0$. When the selection stops, every bad interval $I$ intersects some $I_n$. For the least such $n$, the interval $I$ is disjoint from $I_1,\dots,I_{n-1}$, so $|I|\le|I_n|$ by the choice of $I_n$, and $I$ lies in the interval with the same center as $I_n$ and length $3|I_n|$. Hence, as $|I_n|\ge1$ and $12(f_J-f_0)<\varepsilon(J-3)$, at most $\sum_n(3|I_n|+1)\le4(f_J-f_0)/\varepsilon<J/3-1$ integers lie in bad intervals. As $[J/3,2J/3]$ contains more than $J/3-1$ integers, one of them, $m$, lies in no bad interval. It has the required property, since otherwise, for some $i$, the interval with endpoints $i$ and $m$ would be bad, as $(f_j)$ is nondecreasing.
\end{proof}

\begin{proof}[Proof of the upper bound in \eqref{eq:main}, given Proposition~\ref{prop:noflat}]
As $\pi(n)\le1$, the upper bound in \eqref{eq:main} amounts to $\liminf_n(-\log\pi(n))/\log n>0$. Suppose that this $\liminf$ vanishes. The sequence $(f_j)$ is nondecreasing, as $n\mapsto\pi(n)$ is nonincreasing, and $f_0\ge0$. As $-\log_2\pi(n)\ge f_j$ for $2^j\le n<2^{j+1}$, we have $\liminf_Jf_J/J=0$. Hence there are integers $J_k\to\infty$ with $f_{J_k}/J_k\to0$, and thus $\varepsilon_k\in(0,\frac14]$ with $\varepsilon_k\to0$ and $12(f_{J_k}-f_0)<\varepsilon_k(J_k-3)$. Lemma~\ref{lem:select} gives $m_k\in[J_k/3,2J_k/3]$ with $|f_i-f_{m_k}|\le\varepsilon_k|i-m_k|$ for $0\le i\le J_k$. Set $r_k\coloneqq2^{m_k}$. Fix $t>0$, and let $\ell\coloneqq\lceil|\log_2t|\rceil$, so that $2^{-\ell}\le t\le2^{\ell}$. As $r_k=2^{m_k}$ and $\min(m_k,J_k-m_k)\ge J_k/3\to\infty$, we have, for $k$ large,
\[
2^{m_k-\ell}\le\lfloor tr_k\rfloor\le2^{m_k+\ell}\qquad\text{and}\qquad\ell\le\min(m_k,J_k-m_k).
\]
For the first inequality, note that $2^{m_k-\ell}$ is an integer and at most $tr_k$. Hence, using monotonicity for the two middle inequalities below and the choice of $m_k$ with $i=m_k\pm\ell$ for the two outer ones, we have
\[
2^{-\varepsilon_k\ell}\le\frac{\pi(2^{m_k+\ell})}{\pi(r_k)}\le\frac{\pi(\lfloor tr_k\rfloor)}{\pi(r_k)}\le\frac{\pi(2^{m_k-\ell})}{\pi(r_k)}\le2^{\varepsilon_k\ell},
\]
which gives \eqref{eq:flat1}, as $\varepsilon_k\to0$. For $2^i\le j<2^{i+1}\le2r_k$, monotonicity, the choice of $m_k$, $\varepsilon_k\le\frac14$ and $2^{m_k-i}\le2r_k/j$ give
\[
\pi(j)\le\pi(2^i)\le\pi(r_k)\,2^{\varepsilon_k(m_k-i)}\le\pi(r_k)\,(2r_k/j)^{1/4},
\]
which is \eqref{eq:flat2} with $C_\star=2^{1/4}$ and $a=\frac14$. Thus \eqref{eq:flat1} and \eqref{eq:flat2} hold, contradicting Proposition~\ref{prop:noflat}.
\end{proof}

The rest of this section and Section~\ref{sec:exploration} are devoted to the proof of Proposition~\ref{prop:noflat}. Until the end of Section~\ref{sec:exploration}, we assume, to reach a contradiction, that there exist a sequence of positive integers $r_k\to\infty$ and constants $C_\star<\infty$ and $a\in(0,\frac12)$ satisfying \eqref{eq:flat1} and \eqref{eq:flat2}. Write $o(1)$ for quantities that tend to $0$ as $k\to\infty$, with the uniformity stated in each case, and $o(g)$ for $g\,o(1)$. Set $r\coloneqq r_k$ and $R\coloneqq\lfloor r/(100d)\rfloor$, so that $R\ge1$ for $k$ large. We use only $R+1\ge r/(100d)$ (Lemma~\ref{lem:var} below) and $(d+10)R\le2r$ (Lemmas~\ref{lem:cross} and~\ref{lem:enter} below). By \eqref{eq:flat2} with $j=1$, we have
\begin{equation}\label{eq:rrho}
r\pi(r)\ge\pi(1)r^{1-a}/C_\star\to\infty.
\end{equation}
Let $x_0,\dots,x_R\in\Z^d$ be deterministic vertices with
\begin{equation}\label{eq:spread}
\|x_i-x_j\|\ge|i-j|,\qquad\text{for }0\le i,j\le R,
\end{equation}
for instance the first vertices of a path at distances $0,\dots,R$ from its start. Let $h\in[2r,8r]$ be an integer, and set
\[
W_i\coloneqq\{x_i\lra\partial\Lambda_h(x_i)\}\qquad\text{and}\qquad Y\coloneqq\sum_{i=0}^R\one_{W_i}.
\]
In Lemma~\ref{lem:var} below, we use \eqref{eq:flat1} for $|i-j|$ of order $r$, and \eqref{eq:flat2}, with $a<\frac12$, for smaller $|i-j|$.

\begin{lemma}\label{lem:var}
We have
\[
\E_{\pc}[Y]=(R+1)\pi(h)=(1+o(1))(R+1)\pi(r)\qquad\textup{and}\qquad\Var_{\pc}(Y)=o\big((\E_{\pc}[Y])^2\big),
\]
uniformly in $h\in[2r,8r]$ and in $x_0,\dots,x_R$ satisfying \eqref{eq:spread}.
\end{lemma}

\begin{proof}
By monotonicity and the assumption \eqref{eq:flat1} with $t\in\{2,8\}$, we have $\pi(h)/\pi(r)\to1$. For $i\ne j$, set $n_{ij}\coloneqq\lfloor(|i-j|-1)/2\rfloor$. By \eqref{eq:spread}, the boxes $\Lambda_{n_{ij}}(x_i)$ and $\Lambda_{n_{ij}}(x_j)$ are disjoint. Moreover, $W_i$ implies $x_i\lra\partial\Lambda_{n_{ij}}(x_i)$, and similarly for $j$. By independence, we have $\Pp_{\pc}[W_i\cap W_j]\le\pi(n_{ij})^2$. Fix an integer $M\ge1$, and let $k$ be sufficiently large such that $r\ge3M$. If $|i-j|\ge r/M$, then $n_{ij}\ge\lfloor r/(3M)\rfloor$, so that, by \eqref{eq:flat1}, we have
\[
\Pp_{\pc}[W_i\cap W_j]-\pi(h)^2\le\pi(\lfloor r/(3M)\rfloor)^2-\pi(h)^2=o(\pi(r)^2).
\]
Hence these pairs contribute $o((r\pi(r))^2)$ to $\Var_{\pc}(Y)$. If $3\le|i-j|<r/M$, then $n_{ij}\ge|i-j|/4$. By \eqref{eq:flat2}, and since $a<\frac12$, these pairs contribute at most
\[
2(R+1)\sum_{3\le\ell<r/M}C_\star^2\pi(r)^2(4r/\ell)^{2a}\le C_1(r\pi(r))^2M^{2a-1},
\]
where $C_1<\infty$ depends only on $C_\star$ and $a$. The pairs with $|i-j|\le2$ contribute at most $5(R+1)\pi(h)=o((r\pi(r))^2)$, by \eqref{eq:rrho}. These bounds are uniform in $h$ and in $x_0,\dots,x_R$. Letting $k\to\infty$ and then $M\to\infty$ gives $\Var_{\pc}(Y)=o((r\pi(r))^2)=o((\E_{\pc}[Y])^2)$, since $R+1\ge r/(100d)$.
\end{proof}

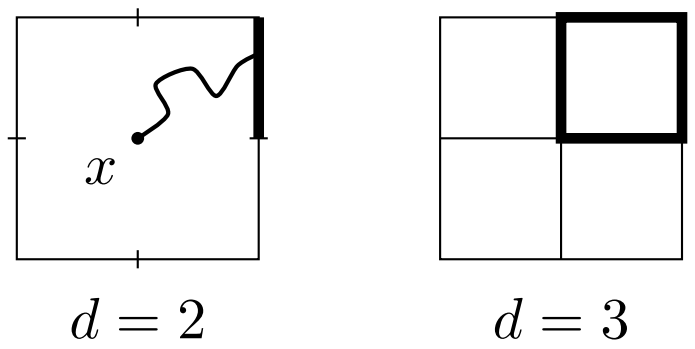
\begin{figure}[ht]
\centering
\begin{tikzpicture}[scale=0.4]
\draw (-2,-2) rectangle (2,2);
\draw (1.85,0)--(2.15,0); \draw (-2.15,0)--(-1.85,0); \draw (0,1.85)--(0,2.15); \draw (0,-2.15)--(0,-1.85);
\draw[line width=2pt] (2,0)--(2,2);
\draw[thick] plot[smooth] coordinates {(0,0) (0.5,0.4) (0.3,0.9) (0.9,1.15) (1.3,0.7) (1.65,1.2) (2,1.4)};
\fill (0,0) circle (3pt); \node[below left] at (0,0) {$x$};
\node[below] at (0,-2.3) {$d=2$};
\begin{scope}[xshift=7cm]
\draw (-2,-2) rectangle (2,2);
\draw (0,-2)--(0,2); \draw (-2,0)--(2,0);
\draw[line width=2pt] (0,0) rectangle (2,2);
\node[below] at (0,-2.3) {$d=3$};
\end{scope}
\end{tikzpicture}
\caption{Left: for $d=2$, the $N_2=8$ quarter-faces of $\Lambda_h(x)$ are the half-sides; an open path from $x$ first hits $\partial\Lambda_h(x)$ on one of them (thick). Right: for $d=3$, a face of $\Lambda_h(x)$ and its four quarter-faces, one of them thick.}
\label{fig:quarter}
\end{figure}

For $x\in\Z^d$ and an integer $h\ge1$, a \emph{quarter-face} of $\Lambda_h(x)$ is a set of the form
\[
\{y\in\Lambda_h(x):s_i(y-x)_i=h\text{ and }s_j(y-x)_j\ge0\text{ for }j\ne i\},\qquad i\in\{1,\dots,d\}\text{ and }s\in\{-1,1\}^d
\]
(Figure~\ref{fig:quarter}; as in \cite{DKT21,KN24}, we keep this name in every dimension). The $N_d\coloneqq d\,2^d$ quarter-faces cover $\partial\Lambda_h(x)$, and the lattice symmetries fixing $x$ (signed permutations of coordinates) act transitively on them. Quarter-faces and these symmetries are used similarly in \cite[(9)]{DKT21} and \cite[Lemma~9]{KN24}, under a lower bound on $\Pp_p[\Lambda_n\lra\partial\Lambda_N]$ for some $n<N$ and under $\theta(p)>0$, respectively, assumptions that Lemma~\ref{lem:var} replaces here.

\begin{lemma}\label{lem:quarter}
For each $i$, let $F_i$ be a deterministic quarter-face of $\Lambda_h(x_i)$, and set
\[
D\coloneqq\bigcap_{i=0}^R\{x_i\nlra F_i\textup{ in }\Lambda_h(x_i)\}.
\]
Then $\Pp_{\pc}[D]=o(1)$, uniformly in $h\in[2r,8r]$, in $x_0,\dots,x_R$ satisfying \eqref{eq:spread} and in the choices of the $F_i$.
\end{lemma}

\begin{proof}
For $0\le i\le R$ and a decreasing event $D_1$, let
\[
\Delta_i(D_1)\coloneqq\Pp_{\pc}[D_1]-\Pp_{\pc}[D_1\mid W_i]
\]
be the decrease of its probability caused by conditioning on $W_i$. As $W_i$ is increasing, the FKG inequality gives $\Delta_i(D_1)\ge0$. For decreasing events $D_1$ and $D_2$, the event $D_1\cup D_2$ is also decreasing, so $\Delta_i(D_1\cup D_2)\ge0$, and inclusion--exclusion gives
\[
\Delta_i(D_1\cap D_2)=\Delta_i(D_1)+\Delta_i(D_2)-\Delta_i(D_1\cup D_2)\le\Delta_i(D_1)+\Delta_i(D_2).
\]
Fix $i$. Let $\mathcal G$ be a set of $N_d$ lattice symmetries fixing $x_i$ such that the sets $g(F_i)$, $g\in\mathcal G$, are the $N_d$ quarter-faces of $\Lambda_h(x_i)$. A lattice symmetry $g$ acts on configurations by $(g\omega)_{\{g(x),g(y)\}}\coloneqq\omega_{\{x,y\}}$ for every edge $\{x,y\}$, and on events by $g(E)\coloneqq\{g\omega:\omega\in E\}$, and $\Pp_{\pc}[g(E)]=\Pp_{\pc}[E]$ for every event $E$. For $g\in\mathcal G$, the event
\[
g(D)=\bigcap_{j=0}^R\{g(x_j)\nlra g(F_j)\textup{ in }\Lambda_h(g(x_j))\}
\]
is decreasing, and $g(W_i)=W_i$, so that $\Delta_i(g(D))=\Delta_i(D)$. Set $D^*\coloneqq\bigcap_{g\in\mathcal G}g(D)$. This event is disjoint from $W_i$, since an open path from $x_i$ to $\partial\Lambda_h(x_i)$, stopped at $\partial\Lambda_h(x_i)$, stays in $\Lambda_h(x_i)$ and ends on a quarter-face. Therefore
\[
\Pp_{\pc}[D]^{N_d}\le\Pp_{\pc}[D^*]=\Delta_i(D^*)\le\sum_{g\in\mathcal G}\Delta_i(g(D))=N_d\Delta_i(D),
\]
where the first inequality is due to the FKG inequality, as $\Pp_{\pc}[g(D)]=\Pp_{\pc}[D]$, the equality holds as $D^*\cap W_i=\emptyset$, and the second inequality is due to the subadditivity of $\Delta_i$. Averaging over $i$ gives
\[
\Pp_{\pc}[D]^{N_d}\le\frac{N_d}{R+1}\sum_i\Delta_i(D)=-N_d\frac{\Cov_{\pc}(\one_D,Y)}{\E_{\pc}[Y]}\le N_d\frac{\Var_{\pc}(Y)^{1/2}}{\E_{\pc}[Y]}=o(1),
\]
where the equality is due to $\Pp_{\pc}[W_i]=\pi(h)$ and $\E_{\pc}[Y]=(R+1)\pi(h)$, the second inequality is due to the Cauchy--Schwarz inequality, and the last estimate is due to Lemma~\ref{lem:var}.
\end{proof}

\section{A block exploration: proof of Proposition~\ref{prop:noflat}}\label{sec:exploration}
We show that $\theta(p')>0$ for some $p'<\pc$, which contradicts the definition of $\pc$ and thus proves Proposition~\ref{prop:noflat}. To this end, we explore blocks, that is, boxes of radius $10r$ indexed by $\Z^2$; we call the elements of $\Z^2$ sites. The core of a block is the concentric box of radius $4r$. A site $v$ will be called successful (Step~2 in the proof of Proposition~\ref{prop:noflat} below) if the origin is connected to the core of the block of $v$ and, for each unvisited neighbor $w$ of $v$, is likely to be connected to the core of the block of $w$. By Lemma~\ref{lem:cross} and Steps~3--6 in the proof of Proposition~\ref{prop:noflat}, the successful sites contain the cluster of the origin in a supercritical site percolation on $\Z^2$.

The geometry in Lemma~\ref{lem:cross} and Steps~2--5 in the proof of Proposition~\ref{prop:noflat} below follow a recent preprint by OpenAI \cite[Sections~5 and~6.1--6.2]{Ope26}, written for $d=3$. That preprint adapts the renormalization of Kozma and Nitzan \cite[Section~4, Lemmas~11--12]{KN24}, which goes back to Barsky, Grimmett and Newman \cite{BGN91} and Grimmett and Marstrand \cite{GM90}. We differ from \cite{Ope26} mainly in two respects. First, Lemma~\ref{lem:extend} follows from Theorem~\ref{thm:path} and Lemma~\ref{lem:quarter}, whereas its counterparts \cite[Lemma~10]{KN24} and \cite[Lemma~4.1]{Ope26} rest on an inequality of Kozma--Nitzan type and on the positivity of $\theta$. Second, Step~6 in the proof of Proposition~\ref{prop:noflat} compares the exploration with site percolation, as in \cite[Section~4]{KN24}, instead of using the contour argument of \cite[Section~6.3]{Ope26}.

\begin{figure}[ht]
\centering
\begin{tikzpicture}[scale=0.4]
\foreach \a in {-2,...,2} \foreach \b in {0,1} {
\draw (2*\a-1,2*\b-1) rectangle (2*\a+1,2*\b+1);
\draw[densely dashed] (2*\a-0.4,2*\b-0.4) rectangle (2*\a+0.4,2*\b+0.4);
}
\draw[line width=1.6pt] (0,0)--(2,0)--(2,2)--(4,2);
\foreach \p in {(0,0),(2,0),(2,2),(4,2)} \fill \p circle (4pt);
\node at (-0.74,-0.2) {\scriptsize $0$};
\draw[gray] (4.4,2.4)--(6.2,3.4) node[right,black] {\small $B_{(2,1)}$};
\end{tikzpicture}
\caption{Blocks $Q_v$ and cores $B_v$ (dashed) in the plane spanned by $e_1$ and $e_2$ (not to scale), and a chain $\vartheta=(0,(1,0),(1,1),(2,1))$ (thick; see Step~2 in the proof of Proposition~\ref{prop:noflat}). The event $H(\vartheta)$ requires an open path from $0$ to $B_{(2,1)}$ that uses only edges of these blocks and edges between consecutive ones.}
\label{fig:blocks}
\end{figure}
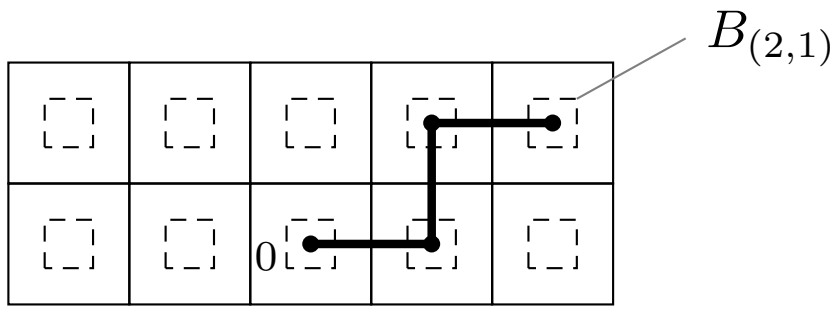

For $v=(v_1,v_2)\in\Z^2$, set
\[
c_v\coloneqq(20r+1)(v_1,v_2,0,\dots,0)\in\Z^d,\qquad Q_v\coloneqq\Lambda_{10r}(c_v),\qquad\text{and}\qquad B_v\coloneqq\Lambda_{4r}(c_v).
\]
We call $Q_v$ the block and $B_v$ the core of $v$; the blocks are disjoint (Figure~\ref{fig:blocks}). For $v\sim w$, $\Pi\subseteq\Z^d$, $x\in\Z^d$ and nonempty $K\subseteq\Z^d$, set
\begin{gather*}
E_{vw}\coloneqq\{\text{edges with one endpoint in }Q_v\text{ and the other in }Q_w\},\\
E(\Pi)\coloneqq\{\text{edges with both endpoints in }\Pi\},\qquad\text{and}\qquad\Dist(x,K)\coloneqq\min\{\|x-y\|:y\in K\}.
\end{gather*} Let $e_1,\dots,e_d$ be the unit coordinate vectors.

The next lemma is where Theorem~\ref{thm:path} enters: if, for every $z$ within distance $R$ of $K$, the box $\Lambda_h(z)$ lies in $\Pi$ and $K'$ contains one of its quarter-faces, then the probability that a vertex outside $\Pi$ is connected to $K$ but not to $K'$ is small. In its proof, vertices of a path replace seed boxes, as in the seedless renormalization of Duminil-Copin, Kozma and Tassion \cite[Section~5]{DKT21}, based on ideas of Martineau and Tassion \cite{MT17}; there, the boxes around these vertices are disjoint, whereas in this paper they may overlap, and Lemma~\ref{lem:var} replaces independence. The bound is uniform in $G$ and in the probabilities of the edges outside $E(\Pi)$, which can be $0$ or $1$, so that the exploration below can condition on revealed edges.

\begin{lemma}\label{lem:extend}
Let $\Pi\subseteq\Z^d$ be finite, and let $G$ be a finite subgraph of $\Z^d$ containing $E(\Pi)$. Let $\Pp^G$ be the law of bond percolation on $G$ in which each edge of $E(\Pi)$ is open with probability $\pc$ and each other edge $e$ of $G$ with some probability $p_e\in[0,1]$. Let $h\in[2r,8r]$ be an integer, and let $K,K'\subseteq\Z^d$, with $K\ne\emptyset$, satisfy, for every $z\in\Z^d$ with $\Dist(z,K)\le R$,
\[
\Lambda_h(z)\subseteq\Pi\qquad\textup{and}\qquad F\subseteq K',\quad\textup{for some quarter-face $F$ of }\Lambda_h(z).
\]
Then
\[
\sup\Pp^G[x\lra K,\,x\nlra K']\to0,\qquad\textup{as }k\to\infty,
\]
where the supremum is over $\Pi$, $G$, $(p_e)$, $h$, $K$, $K'$ as above and $x\in V(G)\setminus\Pi$.
\end{lemma}

\begin{proof}
By assumption, every $z\in\Z^d$ with $\Dist(z,K)\le R$ satisfies $z\in\Lambda_h(z)\subseteq\Pi$. Hence $K\subseteq\Pi\cap V(G)$, as $G$ contains $E(\Pi)$, and $\Dist(x,K)>R$, as $x\notin\Pi$. Let $\gamma\in\cP(x,K)$. Since $\Dist(\cdot,K)$ is $1$-Lipschitz, it changes by at most one at each step of this nearest-neighbor path, from a value larger than $R$ to $0$. So, for each $q\in\{0,\dots,R\}$, there is a vertex $z_q$ of $\gamma$ with $\Dist(z_q,K)=q$, and, by the same Lipschitz property, $z_0,\dots,z_R$ satisfy \eqref{eq:spread} in place of $x_0,\dots,x_R$. By assumption, for each $q$, there is a quarter-face $F_q\subseteq K'$ of $\Lambda_h(z_q)$. Then
\[
\{\gamma\nlra K'\}\subseteq\bigcap_{q=0}^R\{z_q\nlra F_q\textup{ in }\Lambda_h(z_q)\},
\]
and, as $\Lambda_h(z_q)\subseteq\Pi$, the event on the right depends only on the edges of $E(\Pi)$, which are open with probability $\pc$. By Lemma~\ref{lem:quarter}, we have $\Pp^G[\gamma\nlra K']\to0$, uniformly in $\gamma$ and in the other parameters. The probability in the lemma vanishes if $\Pp^G[x\lra K]=0$. Otherwise, Theorem~\ref{thm:path} with $o=x$, $A=K$ and $T=K'\cap V(G)$ gives
\[
\Pp^G[x\lra K,\,x\nlra K']\le\Pp^G[x\nlra K'\mid x\lra K]\le\Big(\max_{\gamma\in\cP(x,K)}\Pp^G[\gamma\nlra K']\Big)^{1/3},
\]
which concludes the proof.
\end{proof}

\begin{lemma}\label{lem:cross}
Let $v\sim w$ and $\Pi\coloneqq Q_v\cup Q_w$, and let $G$ and $\Pp^G$ be as in Lemma~\ref{lem:extend}. Then
\[
\sup\Pp^G[x\lra B_v,\,x\nlra B_w]\to0,\qquad\textup{as }k\to\infty,
\]
where the supremum is over $G$, $(p_e)$, $x\in V(G)\setminus\Pi$ and $v\sim w$.
\end{lemma}

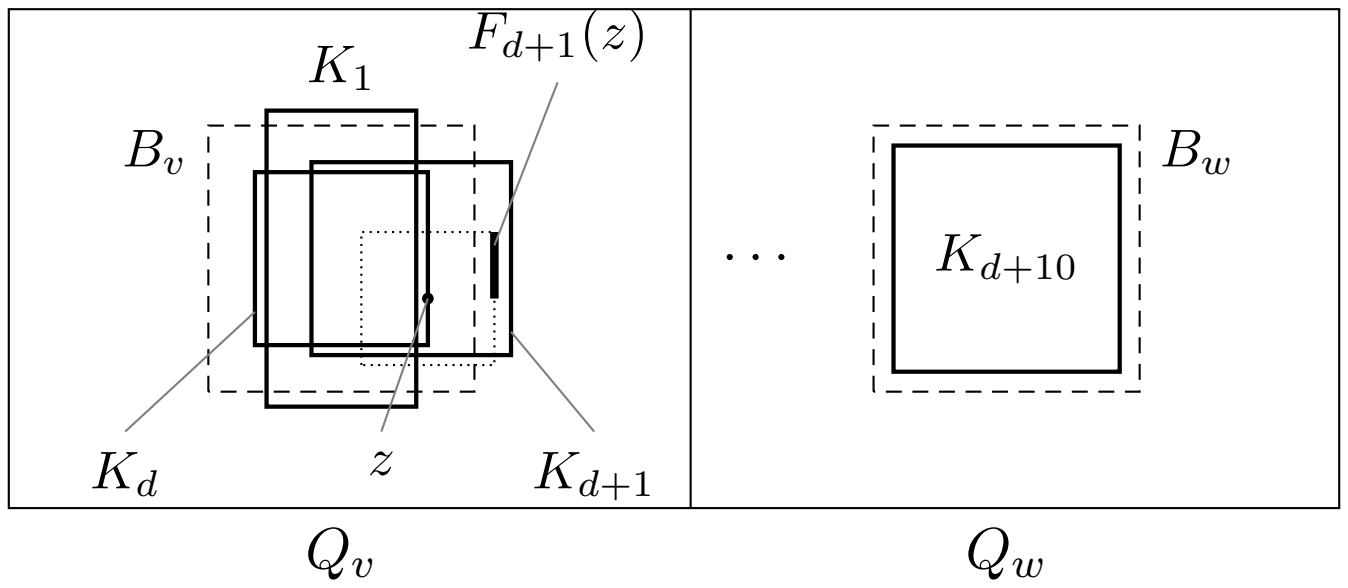
\begin{figure}[ht]
\centering
\begin{tikzpicture}[scale=0.22]
\draw (-10,-7.5) rectangle (30,7.5); \draw (10.5,-7.5)--(10.5,7.5);
\node[below] at (0,-7.5) {$Q_v$}; \node[below] at (20,-7.5) {$Q_w$};
\draw[densely dashed] (-4,-4) rectangle (4,4); \draw[densely dashed] (16,-4) rectangle (24,4);
\node[left] at (-4,3.2) {\small $B_v$}; \node[right] at (24,3.2) {\small $B_w$};
\draw[thick] (-2.25,-4.45) rectangle (2.25,4.45); \node[above] at (0,4.45) {\small $K_1$};
\draw[thick] (-2.6,-2.6) rectangle (2.6,2.6);
\draw[thick] (-0.9,-2.9) rectangle (5.1,2.9);
\draw[densely dotted] (0.6,-3.2) rectangle (4.6,0.8);
\draw[line width=1.6pt] (4.6,-1.2)--(4.6,0.8);
\fill (2.6,-1.2) circle (5pt);
\draw[gray] (-2.6,-1.6)--(-6.5,-5.2) node[below,black] {\small $K_d$};
\draw[gray] (2.6,-1.2)--(1.2,-5.2) node[below,black] {\small $z$};
\draw[gray] (5.1,-2.2)--(7.6,-5.2) node[below,black] {\small $K_{d+1}$};
\node at (12.6,0) {$\cdots$};
\draw[thick] (16.6,-3.4) rectangle (23.4,3.4); \node at (20,0) {\small $K_{d+10}$};
\draw[gray] (4.6,0.4)--(6.5,5.3) node[above,black] {\small $F_{d+1}(z)$};
\end{tikzpicture}
\caption{Geometry of the proof of Lemma~\ref{lem:cross}, in the section of $\Pi=Q_v\cup Q_w$ by the plane spanned by $e_1$ and $e_2$ (not to scale): the cores $B_v,B_w$ (dashed), some of the boxes $K_i$ (thick), a vertex $z$ near $K_d$, its box $\Lambda_{h_{d+1}}(z)$ (dotted) and the quarter-face $F_{d+1}(z)\subseteq K_{d+1}$ (very thick).}
\label{fig:geom}
\end{figure}

\begin{proof}
By symmetry, we may assume that $c_v=0$ and $c_w=(20r+1)e_1$, so that $\Pi=[-10r,30r+1]\times[-10r,10r]^{d-1}$, where intervals denote sets of integers. We apply Lemma~\ref{lem:extend} to the $d+10$ pairs $(K_{i-1},K_i)$ below. At each step, we add $R$ to every half-width, to absorb the distance $R$ in Lemma~\ref{lem:extend}, so translating $B_v$ itself would end with a box larger than $B_w$. Hence $K_1,\dots,K_d$ first shrink $K_0=B_v$ coordinate by coordinate, and $K_{d+1},\dots,K_{d+10}$ then translate $K_d$ into $B_w$ (Figure~\ref{fig:geom}):
\begin{alignat*}{2}
K_i&\coloneqq\prod_{j=1}^d[-t_{ij},t_{ij}],\quad&&t_{ij}\coloneqq\begin{cases}2r+iR,&\text{if }j\le i,\\4r+iR,&\text{if }j>i\end{cases},
\qquad\text{for }0\le i\le d,\quad\text{and}\\
K_{d+m}&\coloneqq\Lambda_{2r+(d+m)R}(u_me_1),\quad&&u_m\coloneqq\begin{cases}2rm,&\text{if }m\le9,\\20r+1,&\text{if }m=10\end{cases},
\qquad\text{for }1\le m\le10.
\end{alignat*}
Since $(d+10)R\le2r$, we have $K_{d+10}\subseteq B_w$. Let $i\in\{1,\dots,d+10\}$ and $z\in\Z^d$ with $\Dist(z,K_{i-1})\le R$, and set $\sgn(0)\coloneqq1$. If $i\le d$, set $h_i\coloneqq2r$, and let $F_i(z)$ be the quarter-face of $\Lambda_{h_i}(z)$ given by
\[
y_i-z_i=-h_i\sgn(z_i)\qquad\text{and}\qquad y_j-z_j\in-\sgn(z_j)[0,h_i],\quad\text{for }j\ne i.
\]
If $i=d+m$, set $h_i\coloneqq u_m-u_{m-1}\in\{2r,2r+1\}$, with $u_0\coloneqq0$, and let $F_i(z)$ be the quarter-face of $\Lambda_{h_i}(z)$ given by
\[
y_1-z_1=h_i\qquad\text{and}\qquad y_j-z_j\in-\sgn(z_j)[0,h_i],\quad\text{for }j\ge2.
\]
We claim that
\begin{equation}\label{eq:geom}
F_i(z)\subseteq K_i\qquad\text{and}\qquad\Lambda_{h_i}(z)\subseteq\Pi.
\end{equation}
First let $i\le d$. Then we have $|z_j|\le t_{(i-1)j}+R$ for every $j$. For $y\in F_i(z)$, we have $|y_i|\le\max(|z_i|-2r,2r)\le2r+iR$, since $|z_i|\le4r+iR$. Moreover, $|y_j|\le\max(|z_j|,2r)\le t_{ij}$ for $j\ne i$, since $t_{ij}=t_{(i-1)j}+R$. Finally, $\Lambda_{2r}(z)\subseteq\Lambda_{6r+dR}\subseteq\Pi$, as $\|z\|\le4r+dR$. Now let $i=d+m$. Then we have $|z_1-u_{m-1}|\le2r+iR$ and $|z_j|\le2r+iR$ for $j\ge2$. For $y\in F_i(z)$, we have $y_1-u_m=z_1-u_{m-1}$ and $|y_j|\le\max(|z_j|,h_i)\le2r+iR$ for $j\ge2$. Moreover, $\Lambda_{h_i}(z)\subseteq[-6r-1,24r+1]\times[-6r-1,6r+1]^{d-1}\subseteq\Pi$, since $(d+10)R\le2r$. This proves \eqref{eq:geom}. Hence Lemma~\ref{lem:extend} applies to $(K,K',h)=(K_{i-1},K_i,h_i)$ for $1\le i\le d+10$. As $K_0=B_v$ and $K_{d+10}\subseteq B_w$, considering the least $i$ with $x\nlra K_i$ gives
\[
\{x\lra B_v,\,x\nlra B_w\}\subseteq\bigcup_{i=1}^{d+10}\{x\lra K_{i-1},\,x\nlra K_i\},
\]
and a union bound concludes the proof.
\end{proof}

The next lemma will be used to start the exploration (Step~4 in the proof of Proposition~\ref{prop:noflat} below).

\begin{lemma}\label{lem:enter}
For $w\in\Z^2$ and a face $\Phi=\{y\in Q_w:s(y-c_w)_j=10r\}$ of $Q_w$, where $j\in\{1,\dots,d\}$ and $s\in\{-1,1\}$, we have $\Pp_{\pc}[B_w\lra\Phi\textup{ in }Q_w]=1-o(1)$, uniformly in $w$ and $\Phi$.
\end{lemma}

\begin{proof}
Choose $\ell\in\{1,\dots,d\}\setminus\{j\}$, and set $x_q\coloneqq c_w+2rs\,e_j+q\,e_\ell$ for $0\le q\le R$. These vertices lie in $B_w$ and satisfy \eqref{eq:spread}, and $\Lambda_{8r}(x_q)\subseteq Q_w$. The face $\{y\in\Lambda_{8r}(x_q):s(y-x_q)_j=8r\}$ of $\Lambda_{8r}(x_q)$ lies in $\Phi$; let $F_q$ be a quarter-face of $\Lambda_{8r}(x_q)$ contained in it. By Lemma~\ref{lem:quarter} with $h=8r$, with probability $1-o(1)$, some $x_q$ is connected to $F_q$ in $\Lambda_{8r}(x_q)$. On this event, we have $B_w\lra\Phi$ in $Q_w$, as $x_q\in B_w$, $F_q\subseteq\Phi$ and $\Lambda_{8r}(x_q)\subseteq Q_w$.
\end{proof}

\begin{proof}[Proof of Proposition~\ref{prop:noflat}]
\emph{Step 1: parameters.} Let $p^{\rm site}_c$ be the critical parameter of site percolation on $\Z^2$, which satisfies $p^{\rm site}_c\le6/7$ by \cite[Theorem~5.3]{GHM01}. Fix $\zeta,\eta\in(0,1)$ with $\varepsilon_0\coloneqq\zeta+4\eta/\zeta<1-p^{\rm site}_c$; in Step~5 below, $\varepsilon_0$ will bound a failure probability. By Lemmas~\ref{lem:cross} and~\ref{lem:enter}, we can fix $k$, hence $r$, such that $\Pp^G[x\lra B_v,\,x\nlra B_w]<\eta/2$ and $\Pp_{\pc}[B_w\lra\Phi\text{ in }Q_w]>1-\zeta/2$, uniformly in the parameters of these lemmas. Then fix $p'\in(0,\pc)$ with $|E(Q_0\cup Q_{(1,0)})|(\pc-p')<\min(\eta,\zeta)/2$. For $\Pi\coloneqq Q_v\cup Q_w$, couple the configurations on $E(\Pi)$ at $\pc$ and at $p'$ by common uniform random variables. By a union bound, the two configurations differ with probability at most $|E(\Pi)|(\pc-p')$, uniformly in $G$. Hence, writing $\Pp^G_{p'}$ for the law obtained from $\Pp^G$ by giving the edges of $E(\Pi)$ the parameter $p'$, we have
\begin{equation}\label{eq:pprime}
\Pp^G_{p'}[x\lra B_v,\,x\nlra B_w]<\eta\qquad\text{and}\qquad\Pp_{p'}[B_w\lra\Phi\text{ in }Q_w]>1-\zeta.
\end{equation}
From now on, all edges have parameter $p'$.

\emph{Step 2: the exploration.} A chain is a sequence $\vartheta=(v_0,\dots,v_m)$ of distinct sites with $v_0=0$ and $v_{j-1}\sim v_j$ for $1\le j\le m$. Let $G(\vartheta)$ be the graph spanned by the edges of $\bigcup_{j=0}^mE(Q_{v_j})\cup\bigcup_{j=1}^mE_{v_{j-1}v_j}$; it has no edges between nonconsecutive blocks. Set
\[
H(\vartheta)\coloneqq\{0\lra B_{v_m}\text{ in }G(\vartheta)\}.
\]
We condition on the event $\mathcal O$, of positive probability, that all edges of $E(Q_0)$ and of the $E_{0u}$, $u\sim0$, are open. We reveal edges in stages, and $\cF$ denotes the $\sigma$-algebra generated by the edges revealed so far. Initially, the edges of $E(Q_0)$ and of the $E_{0u}$ are revealed, $0$ is successful, the sites $0$ and $u\sim0$ are visited, and a queue contains the chains $(0,u)$, $u\sim0$, in a fixed order. At each stage, as long as the queue is nonempty, remove the first chain $\vartheta=(\dots,v',v)$ from the queue and process $v$ as follows. Reveal the unrevealed edges of $E(Q_v)\cup E_{v'v}$, and let $\mathcal W$ be the set of unvisited neighbors of $v$. Let $\cF_-$ and $\cF_+$ be the $\sigma$-algebras before and after these edges are revealed, and set
\[
\psi_w\coloneqq\Pp_{p'}[H(\vartheta,w)\mid\cF_+],\qquad\text{for }w\in\mathcal W,
\]
where $(\vartheta,w)$ is $\vartheta$ followed by $w$. Declare $v$ successful if $H(\vartheta)$ occurs and
\[
\psi_w>1-\zeta,\qquad\text{for all }w\in\mathcal W.
\]
In this case, the sites of $\mathcal W$ become visited, and the chains $(\vartheta,w)$, $w\in\mathcal W$, are appended to the queue in a fixed order. Otherwise, nothing is appended. Every visited site $w\ne0$ is the last site of exactly one chain that enters the queue, and this chain is eventually processed, as chains are processed in the order in which they enter the queue.

\emph{Step 3: the revealed edges.} The revealed edges are those of $E(Q_0)$, of the $E_{0u}$, and of $E(Q_u)\cup E_{u'u}$ for the processed sites $u$, where $(\dots,u',u)$ is the chain of $u$. At each stage, the edges to be revealed are determined by those revealed before, so, given $\cF$, the unrevealed edges are independent, each open with probability $p'$. As the blocks are disjoint, no edge with an endpoint in $Q_w$ is revealed while $w$ is unvisited. Moreover, while a chain $(\dots,v,w)$ is in the queue, all edges of its graph are revealed except those of $E(Q_w)$ and, if $v\ne0$, those of $E_{vw}$. Indeed, if $E_{vw}=E_{u'u}$ for a processed site $u$, then $u=v$ and $u'=w$, as $w$ is not processed; but $w$ was unvisited when $v$ was processed.

\emph{Step 4: the chains in the queue.} At every stage, every chain $\vartheta$ in the queue satisfies $\Pp_{p'}[H(\vartheta)\mid\cF]>1-\zeta$. For a chain $(0,u)$, this follows from \eqref{eq:pprime}: on $\mathcal O$, the origin is connected in $G((0,u))$ to every vertex of the face $\Phi_u$ of $Q_u$ adjacent to $Q_0$, so $H((0,u))$ contains $\{B_u\lra\Phi_u\text{ in }Q_u\}$, and the edges of $E(Q_u)$ are unrevealed (Step~3). A chain $(\vartheta,w)$ appended when $v$ is declared successful satisfies $\Pp_{p'}[H(\vartheta,w)\mid\cF_+]=\psi_w>1-\zeta$, and this conditional probability does not change later, as the unrevealed edges of $G(\vartheta,w)$ remain unrevealed until $(\vartheta,w)$ is processed (Step~3).

\emph{Step 5: the probability of failure.} We show that, when a chain $\vartheta=(\dots,v',v)$ is processed, the conditional probability given $\cF_-$ that $v$ is not successful is less than $\varepsilon_0$. Let $w\in\mathcal W$ and $\Pi\coloneqq Q_v\cup Q_w$. By Step~3, given $\cF_-$, the edges of $E(\Pi)$ are unrevealed and independent, each open with probability $p'$, and the other edges of $G(\vartheta,w)$ are revealed or in $E_{v'v}$. Moreover, $0\notin\Pi$, as $v,w\ne0$, and we have $H(\vartheta)\subseteq\{0\lra B_v\text{ in }G(\vartheta,w)\}$ and $H(\vartheta,w)=\{0\lra B_w\text{ in }G(\vartheta,w)\}$. Hence \eqref{eq:pprime} with $G=G(\vartheta,w)$ and $x=0$ gives $\Pp_{p'}[H(\vartheta)\setminus H(\vartheta,w)\mid\cF_-]<\eta$. Therefore, we have
\[
\zeta\,\Pp_{p'}\big[H(\vartheta),\,\psi_w\le1-\zeta\,\big|\,\cF_-\big]\le\E_{p'}\big[\one_{H(\vartheta)}(1-\psi_w)\,\big|\,\cF_-\big]=\Pp_{p'}\big[H(\vartheta)\setminus H(\vartheta,w)\,\big|\,\cF_-\big]<\eta,
\]
where the first inequality holds as $1-\psi_w\ge\zeta$ on $\{\psi_w\le1-\zeta\}$, and the equality holds as $H(\vartheta)$ is determined by $\cF_+$ and $\cF_-\subseteq\cF_+$. As $v$ is successful if $H(\vartheta)$ occurs and $\psi_w>1-\zeta$ for all $w\in\mathcal W$, we obtain
\[
\Pp_{p'}[v\text{ is not successful}\mid\cF_-]\le\Pp_{p'}[H(\vartheta)^c\mid\cF_-]+\sum_{w\in\mathcal W}\Pp_{p'}\big[H(\vartheta),\,\psi_w\le1-\zeta\,\big|\,\cF_-\big]<\zeta+4\eta/\zeta=\varepsilon_0,
\]
where the last inequality is due to Step~4, the previous display and $|\mathcal W|\le4$.

\emph{Step 6: comparison with site percolation.} We realize the exploration under $\Pp_{p'}[\,\cdot\mid\mathcal O]$ with independent random variables $U_v$, $v\in\Z^2$, uniform on $[0,1]$, and additional independent randomness. For $v\in\Z^2$, set $\xi_v\coloneqq\one_{\{U_v\le1-\varepsilon_0\}}$. When a site $v$ is processed, let $a_v\coloneqq\Pp_{p'}[v\text{ is successful}\mid\cF_-]$, declare $v$ successful if $U_v\le a_v$, and then sample the edges of this stage from their conditional law given $\cF_-$ and this decision; edges that are never revealed are sampled independently. Each $U_v$ is used at most once, at a stage determined by $\cF_-$, so, by induction on the stages, the edges and the decisions have the same law as in Step~2. The variables $\xi_v$ form a Bernoulli site percolation on $\Z^2$ with parameter $1-\varepsilon_0$. By Step~5, we have $a_v>1-\varepsilon_0$, so every processed site $v$ with $\xi_v=1$ is successful. Moreover, every neighbor $u\ne0$ of a successful site is visited, hence eventually processed (Step~2). By induction along paths from $0$, all sites of the cluster of $0$ in $\{v:\xi_v=1\}$ are successful. As $1-\varepsilon_0>p^{\rm site}_c$, this cluster is infinite with positive probability, by the definition of $p^{\rm site}_c$. On this event, infinitely many sites are successful, so $|\cC_0|=\infty$, as each successful site $v\ne0$ satisfies $0\lra B_v$ and the cores $B_v$ are disjoint. Hence
\[
\theta(p')\ge\Pp_{p'}[\mathcal O]\,\Pp_{p'}[|\cC_0|=\infty\mid\mathcal O]>0,
\]
which contradicts $p'<\pc$.
\end{proof}

\section{Proofs of the lower bound and of Corollary~\ref{cor:conseq}}\label{sec:lower}
In this section, we first prove the lower bound in \eqref{eq:main}, using an observation of Hammersley, and then deduce Corollary~\ref{cor:conseq} from \eqref{eq:main}.

\begin{proof}[Proof of the lower bound in \eqref{eq:main}]
For a finite set $S\ni0$, set
\[
\phi_p(S)\coloneqq p\sum_{x\in S}\sum_{y\notin S,\,y\sim x}\Pp_p[0\lra x\text{ in }S].
\]
By an observation of Hammersley \cite{Ham57} (see \cite[Claim~1 in the proof of Theorem~3.3, and Remark~3.4]{DC22}), if $\phi_p(\Lambda_n)<1$ for some $n$, then $\Pp_p[0\lra\partial\Lambda_N]$ decays exponentially in $N$, so $\theta(p)=0$. As $p\mapsto\phi_p(\Lambda_n)$ is continuous and $\theta(p)>0$ for $p>\pc$, we get $\phi_{\pc}(\Lambda_n)\ge1$ for every $n\ge1$; see also \cite[Remark~3.6]{DC22} and \cite[Section~1.2]{DCT16}. Let $m\ge1$, $n\coloneqq2m+1$ and $x\in\partial\Lambda_n$. The boxes $\Lambda_m$ and $\Lambda_m(x)$ are disjoint, and $0\lra x$ implies $0\lra\partial\Lambda_m$ and $x\lra\partial\Lambda_m(x)$. Hence, by independence, we have $\Pp_{\pc}[0\lra x]\le\pi(m)^2$. Only the vertices of $\partial\Lambda_n$ contribute to $\phi_{\pc}(\Lambda_n)$, each with at most $d$ neighbors outside $\Lambda_n$, and $|\partial\Lambda_n|\le2d(2n+1)^{d-1}$. Therefore
\[
1\le\phi_{\pc}(\Lambda_n)\le d\,|\partial\Lambda_n|\,\pi(m)^2\le2d^2(7m)^{d-1}\pi(m)^2,
\]
which gives the lower bound with $c\coloneqq(2d^2)^{-1/2}7^{-(d-1)/2}$.
\end{proof}

\begin{proof}[Proof of Corollary~\ref{cor:conseq}]
Let $\|x\|=n\ge3$. The same argument with $m\coloneqq\lfloor(n-1)/2\rfloor\ge n/6$ gives $\Pp_{\pc}[0\lra x]\le\pi(m)^2\le C^2m^{-2\alpha}$, by \eqref{eq:main}. Small values of $\|x\|$ are absorbed into $C'$. As $|\partial\Lambda_n|\le2d(2n+1)^{d-1}$ and $2\alpha\le d-1$ by \eqref{eq:main}, summing over $x\in\Lambda_\ell$ gives $\E_{\pc}[|\cC_0\cap\Lambda_\ell|]\le C_2\ell^{d-2\alpha}$ for some $C_2<\infty$ and every integer $\ell\ge1$. On $\{0\nlra\partial\Lambda_\ell\}$, we have $\cC_0\subseteq\Lambda_{\ell-1}$. Hence the Markov inequality gives
\[
\Pp_{\pc}[|\cC_0|\ge v]\le\pi(\ell)+\frac{\E_{\pc}[|\cC_0\cap\Lambda_\ell|]}{v}\le C\ell^{-\alpha}+\frac{C_2\ell^{d-2\alpha}}{v}.
\]
The choice $\ell\coloneqq\lceil v^{1/(d-\alpha)}\rceil$ gives the second bound. The last claim holds for $s\le0$ because $|\cC_0|\ge1$, and, for $0<s<\alpha/(d-\alpha)$, it follows from the second bound and $\E_{\pc}[|\cC_0|^s]=\sum_{v\ge1}(v^s-(v-1)^s)\,\Pp_{\pc}[|\cC_0|\ge v]$.
\end{proof}

\section{Further questions}\label{sec:future}
We list several natural questions raised by Theorems~\ref{thm:main} and~\ref{thm:path}.

\runin{Explicit exponents.} The value of $\alpha$ can be made explicit: with explicit bounds in place of each $o(1)$ in Sections~\ref{sec:arms} and~\ref{sec:exploration}, and with $M$ in the proof of Lemma~\ref{lem:var} chosen first, then $\varepsilon$ and then $J$, the argument gives an explicit $\varepsilon>0$ such that, for all large $J$, no $m$ as in Lemma~\ref{lem:select} exists for $f_j=-\log_2\pi(2^j)$; by Lemma~\ref{lem:select}, this gives $\pi(n)\le Cn^{-\varepsilon/12}$. Can one obtain a rather sharp explicit exponent, for instance from a bound $\pi(Kr)\le(1-c)\pi(r)$ for all $r\ge1$, with fixed $K\ge2$ and $c\in(0,1)$, which gives $\alpha=-\log(1-c)/\log K$?

\runin{Quasi-multiplicativity.} For $1\le m\le n$, let $\pi(m,n)\coloneqq\Pp_{\pc}[\partial\Lambda_m\lra\partial\Lambda_n\text{ in }\Lambda_n\setminus\Lambda_{m-1}]$, so that $\pi(n)\le\pi(m)\pi(m,n)$, by independence (consider the first and last visits of an arm to $\partial\Lambda_m$). In two dimensions, the reverse inequality holds up to a constant \cite{Kes87}. Basu and Sapozhnikov \cite[Section~1]{BS17} expect a general form of it for $d<6$ and explain why it fails for $d>6$. Is there $c>0$ such that, for $d=3$,
\[
\pi(n)\ge c\,\pi(m)\,\pi(m,n),\qquad\text{for all }1\le m\le n?
\]

\runin{Other models.} Inequality \eqref{eq:KN} has been extended to percolation on hypergraphs, including site percolation (\cite{Cha26}, \cite[Section~2]{Ope26}, \cite{BR26,Jor26}), and to random-cluster models with $q\ge1$ and free boundary conditions (\cite[Corollary~1]{JLS26}, \cite[Section~5]{Jor26}). Does \eqref{eq:path}, possibly with another exponent, extend to these models?

\runin{Existence of the one-arm exponent.} Does $\lim_{n\to\infty}(-\log\pi(n))/\log n$ exist for $3\le d\le10$? For $d\ge11$, it equals $2$ \cite[Theorem~1.6]{FvdH17}.


\begin{thebibliography}{vEGPS25}

\bibitem[AB87]{AB87} Michael Aizenman and David~J. Barsky. Sharpness of the phase transition in percolation models.
\emph{Comm.\ Math.\ Phys.}, 108(3):489--526, 1987.

\bibitem[AKN87]{AKN87} Michael Aizenman, Harry Kesten, and Charles~M. Newman. Uniqueness of the infinite cluster and
continuity of connectivity functions for short and long range percolation. \emph{Comm.\ Math.\ Phys.}, 111(4):505--531, 1987.

\bibitem[BGN91]{BGN91} David~J. Barsky, Geoffrey~R. Grimmett, and Charles~M. Newman. Percolation in
half-spaces: equality of critical densities and continuity of the percolation probability.
\emph{Probab.\ Theory Related Fields}, 90(1):111--148, 1991.

\bibitem[BH57]{BH57} S.~R. Broadbent and J.~M. Hammersley. Percolation processes. I. Crystals and mazes.
\emph{Proc.\ Cambridge Philos.\ Soc.}, 53:629--641, 1957.

\bibitem[BR26]{BR26} Arthur Blanc-Renaudie. Notes on Kozma and Nitzan's proof of $\theta(p_c)=0$.
\href{https://arxiv.org/abs/2610.10502}{arXiv:2610.10502}, 2026.

\bibitem[BS17]{BS17} Deepan Basu and Artem Sapozhnikov. Kesten's incipient infinite cluster and quasi-multiplicativity
of crossing probabilities. \emph{Electron.\ Commun.\ Probab.}, 22, 12~pp., 2017.

\bibitem[CC26]{CC26} ChatGPT~5.6 Sol and Claude Fable~5.1. Kozma--Nitzan connection inequalities for
Bernoulli percolation. AI-generated manuscript, prompted by A.~Bou-Rabee, version of 5 September 2026.
\url{https://nitromannitol.github.io/kn1-verification-b80e9/document/kn_summary.pdf}, 2026.

\bibitem[Cer15]{Cer15} Rapha\"el Cerf. A lower bound on the two-arms exponent for critical percolation on the lattice.
\emph{Ann.\ Probab.}, 43(5):2458--2480, 2015.

\bibitem[Cha26]{Cha26} ChatGPT~5.6, with Claude Opus~5 and GLM~5.3. Percolation at criticality. AI-generated exposition,
prompted by A.~Bou-Rabee, version of 5 September 2026. \url{https://nitromannitol.github.io/site-percolation-7d3f2/}, 2026.

\bibitem[DC22]{DC22} Hugo Duminil-Copin. Introduction to Bernoulli percolation. Lecture notes,
IHES, version of 2~November 2022.
\url{https://www.unige.ch/~duminil/publi/2017percolation.pdf}, 2022.

\bibitem[DCT16]{DCT16} Hugo Duminil-Copin and Vincent Tassion. A new proof of the sharpness of the phase
transition for Bernoulli percolation and the Ising model. \emph{Comm.\ Math.\ Phys.}, 343(2):725--745,
2016.

\bibitem[Dem26]{Dem26} Daniil Demin. Polynomial one-arm decay and the correlation length in Bernoulli percolation.
Zenodo, \url{https://doi.org/10.5281/zenodo.25143778}, version~1.0, 13~December 2026.

\bibitem[DKT21]{DKT21} Hugo Duminil-Copin, Gady Kozma, and Vincent Tassion. Upper bounds on the percolation correlation
length. In \emph{In and Out of Equilibrium~3}, Progr.\ Probab., pages 347--369. Springer, 2021.

\bibitem[DST16]{DST16} Hugo Duminil-Copin, Vladas Sidoravicius, and Vincent Tassion. Absence of infinite
cluster for critical Bernoulli percolation on slabs. \emph{Comm.\ Pure Appl.\ Math.}, 69(7):1397--1411, 2016.

\bibitem[ES88]{ES88} Robert~G. Edwards and Alan~D. Sokal. Generalization of the
Fortuin--Kasteleyn--Swendsen--Wang representation and Monte Carlo algorithm. \emph{Phys.\ Rev.\ D},
38(6):2009--2012, 1988.

\bibitem[FKG71]{FKG71} C.~M. Fortuin, P.~W. Kasteleyn, and J.~Ginibre. Correlation inequalities on some
partially ordered sets. \emph{Comm.\ Math.\ Phys.}, 22(2):89--103, 1971.

\bibitem[FvdH17]{FvdH17} Robert Fitzner and Remco van der Hofstad. Mean-field behavior for
nearest-neighbor percolation in $d>10$. \emph{Electron.\ J.\ Probab.}, 22, paper no.~43, 65~pp., 2017.

\bibitem[GHK14]{GHK14} Geoffrey~R. Grimmett, Alexander~E. Holroyd, and Gady Kozma. Percolation of finite
clusters and infinite surfaces. \emph{Math.\ Proc.\ Cambridge Philos.\ Soc.}, 156(2):263--279, 2014.

\bibitem[GHM01]{GHM01} Hans-Otto Georgii, Olle H\"aggstr\"om, and Christian Maes. The random geometry
of equilibrium phases. In C.~Domb and J.~L. Lebowitz, editors, \emph{Phase Transitions and Critical Phenomena}, volume~18, pages 1--142. Academic Press, San Diego, 2001.

\bibitem[GM90]{GM90} Geoffrey~R. Grimmett and John~M. Marstrand. The supercritical phase of percolation is
well behaved. \emph{Proc.\ Roy.\ Soc.\ London Ser.\ A}, 430(1879):439--457, 1990.

\bibitem[Gou26]{Gou26} Jean-Baptiste Gou\'er\'e. On the proof of the Kozma--Nitzan conjecture.
\href{https://arxiv.org/abs/2610.30063}{arXiv:2610.30063}, 2026.

\bibitem[Gri99]{Gri99} Geoffrey Grimmett. \emph{Percolation}, volume 321 of \emph{Grundlehren der
mathematischen Wissenschaften}. Springer-Verlag, Berlin, second edition, 1999.

\bibitem[Ham57]{Ham57} J.~M. Hammersley. Percolation processes: Lower bounds for the critical probability.
\emph{Ann.\ Math.\ Statist.}, 28:790--795, 1957.

\bibitem[Har08]{Har08} Takashi Hara. Decay of correlations in nearest-neighbor self-avoiding walk, percolation, lattice trees
and animals. \emph{Ann.\ Probab.}, 36(2):530--593, 2008.

\bibitem[Har60]{Har60} T.~E. Harris. A lower bound for the critical probability in a certain percolation
process. \emph{Proc.\ Cambridge Philos.\ Soc.}, 56:13--20, 1960.

\bibitem[HS90]{HS90} Takashi Hara and Gordon Slade. Mean-field critical behaviour for percolation in high
dimensions. \emph{Comm.\ Math.\ Phys.}, 128(2):333--391, 1990.

\bibitem[Hut21]{Hut21} Tom Hutchcroft. Power-law bounds for critical long-range percolation below the upper-critical
dimension. \emph{Probab.\ Theory Related Fields}, 181(1--3):533--570, 2021.

\bibitem[JLS26]{JLS26} J.~Jiang, S.~Lang, and Y.~Sun. A connection inequality for the random-cluster model.
\href{https://arxiv.org/abs/2610.26419}{arXiv:2610.26419}, 2026.

\bibitem[Jor26]{Jor26} Joost Jorritsma. Exploration-based proof of the Kozma--Nitzan inequality.
\href{https://arxiv.org/abs/2612.12949}{arXiv:2612.12949}, 2026.

\bibitem[Kes80]{Kes80} Harry Kesten. The critical probability of bond percolation on the square lattice
equals $\frac12$. \emph{Comm.\ Math.\ Phys.}, 74(1):41--59, 1980.

\bibitem[Kes87]{Kes87} Harry Kesten. Scaling relations for 2D-percolation. \emph{Comm.\ Math.\ Phys.},
109(1):109--156, 1987.

\bibitem[KN11]{KN11} Gady Kozma and Asaf Nachmias. Arm exponents in high dimensional percolation.
\emph{J.\ Amer.\ Math.\ Soc.}, 24(2):375--409, 2011.

\bibitem[KN24]{KN24} Gady Kozma and Shahaf Nitzan. A reduction of the $\theta(p_c)=0$ problem to a
conjectured inequality. \href{https://arxiv.org/abs/2401.12397}{arXiv:2401.12397}, 2024.

\bibitem[Led26]{Led26} Justin Leder. $\theta(p_c)=0$ for Bernoulli bond percolation on $\mathbb Z^d$ in all
dimensions $d\ge2$, in Lean~4/Mathlib. Lean formalization produced by Anthropic's Claude under the author's direction. \url{https://github.com/anthropics/formal-math/tree/795efb86f191735c5481675763537cfb4ff37e55/percolation}, 2026.

\bibitem[LSW02]{LSW02} Gregory~F. Lawler, Oded Schramm, and Wendelin Werner. One-arm exponent for
critical 2D percolation. \emph{Electron.\ J.\ Probab.}, 7, paper no.~2, 13~pp., 2002.

\bibitem[Mar98]{Mar98} Philippe Marchal. The best bounds in a theorem of Russell Lyons. \emph{Electron.\ Comm.\ Probab.}, 3:91--94, 1998.

\bibitem[MT17]{MT17} S\'ebastien Martineau and Vincent Tassion. Locality of percolation for abelian Cayley graphs.
\emph{Ann.\ Probab.}, 45(2):1247--1277, 2017.

\bibitem[NTW17]{NTW17} Charles~M. Newman, Vincent Tassion, and Wei Wu. Critical percolation and the minimal spanning tree
in slabs. \emph{Comm.\ Pure Appl.\ Math.}, 70(11):2084--2120, 2017.

\bibitem[Ope26]{Ope26} OpenAI. Critical bond and site percolation on the cubic lattice. Preprint,
\url{https://github.com/openai/math/tree/adc7f1241b42e322a6451854ab7e4b4c146bf78a/preprints/Critical-bond-and-site-percolation-on-the-cubic-lattice-September-24-2026},
September 2026.

\bibitem[Pei26a]{Pei26a} Yan~Ru Pei. Polynomial one-arm decay for the critical Ising model in dimension
three. \href{https://arxiv.org/abs/2612.12311}{arXiv:2612.12311}, 2026.

\bibitem[Pei26b]{Pei26b} Yan~Ru Pei. An explicit rate for the critical one-arm probability of Bernoulli
percolation. Zenodo, \url{https://doi.org/10.5281/zenodo.24263987}, November 2026.

\bibitem[Rus78]{Rus78} Lucio Russo. A note on percolation. \emph{Z.\ Wahrsch.\ Verw.\ Gebiete},
43(1):39--48, 1978.

\bibitem[Smi01]{Smi01} Stanislav Smirnov. Critical percolation in the plane: conformal invariance, Cardy's
formula, scaling limits. \emph{C. R. Acad.\ Sci.\ Paris S\'er.\ I Math.}, 333(3):239--244, 2001.

\bibitem[SW78]{SW78} P.~D. Seymour and D.~J.~A. Welsh. Percolation probabilities on the square lattice.
\emph{Ann.\ Discrete Math.}, 3:227--245, 1978.

\bibitem[vdBHK06]{vdBHK06} J.~van den Berg, O.~H\"aggstr\"om, and J.~Kahn. Some conditional correlation
inequalities for percolation and related processes. \emph{Random Structures Algorithms},
29(4):417--435, 2006.

\bibitem[vEGPS25]{vEGPS25} Diederik van Engelenburg, Christophe Garban, Romain Panis, and Franco Severo.
One-arm exponents of the high-dimensional Ising model. \href{https://arxiv.org/abs/2510.23423}{arXiv:2510.23423}, 2025.

\end{thebibliography}
\end{document}